\documentclass[11pt,reqno]{amsart}
\usepackage[letterpaper,textwidth=6.20in,textheight=9in,centering,headsep=16pt]{geometry}
\usepackage{amssymb,microtype,enumitem}
\usepackage{tikz}
\usetikzlibrary{arrows.meta}
\usepackage[hidelinks,bookmarksnumbered]{hyperref}
\setlist{topsep=4pt,itemsep=2pt,parsep=0pt,leftmargin=2em}
\newcommand{\minus}{\mathbin{\smallsetminus}}
\newtheorem{theorem}{Theorem}[section]
\newtheorem{lemma}[theorem]{Lemma}
\newtheorem{proposition}[theorem]{Proposition}
\newtheorem{corollary}[theorem]{Corollary}

\theoremstyle{plain}
\newtheorem{conjecture}[theorem]{Conjecture}
\theoremstyle{definition}
\newtheorem{question}[theorem]{Question}
\numberwithin{equation}{section}
\newlist{steps}{enumerate}{3}
\setlist[steps]{font=\normalfont\bfseries\small,align=left,labelsep=.45em,itemsep=5.5pt,topsep=5pt}
\setlist[steps,1]{label=\arabic*.,leftmargin=2.25em}
\setlist[steps,2]{label*=\arabic*,leftmargin=2.7em}
\setlist[steps,3]{label*={.}\arabic*,leftmargin=3.3em}
\newcommand\why[1]{\unskip\hspace{.48em plus .2em}\textit{\small\mbox{(#1)}}}
\newcommand\parthead[1]{\clearpage\subsection*{#1}}
\newcommand\finish{\hfill\qedsymbol}

\title[A partition proof of the Borodin--Kostochka conjecture]
  {A partition proof of the Borodin--Kostochka conjecture}
\date{}
\author{Brian Rabern}
\author{Chris Vlessis}
\thanks{This work grew out of Landon Rabern's papers, dissertation,
and research notes on graph coloring. We directed AI agents in developing
and formalizing both proofs in Lean and in preparing this manuscript.
We completed our first Lean proof before learning of Wang's preprint.
We subsequently \href{https://github.com/brianrabern/bkdb/blob/e944dddf99619d93a0069699e01157bbbf54ccb9/docs/WANG_MAP.md\#review-of-the-agent-logs}{reviewed the project files and all recorded
Codex and Claude session files} and found no reference to Wang's
preprint before verification.}

\hypersetup{pdfauthor={Brian Rabern and Chris Vlessis},
  pdftitle={A partition proof of the Borodin--Kostochka conjecture}}
\begin{document}
\begin{abstract}
We give a proof, formalized in Lean~4, that every finite simple
graph $G$ with $\Delta(G)\ge 9$ satisfies
$\chi(G)\le\max\{\omega(G),\Delta(G)-1\}$. The main step is to
partition a $K_9$-free graph of maximum degree at most nine into two
$4$-colorable subgraphs. We do this by exchanging vertices between
the parts. We choose the exchanges so that a return to an earlier
$5$-critical subgraph would give an edge cut of size at most
three in another $5$-critical graph. The exceptional case reduces
to a list coloring problem on eleven vertices. We obtained our
first Lean proof independently of Wang. The proof given
here combines ideas from his endgame with ours.
\end{abstract}
\maketitle
\markboth{Brian Rabern and Chris Vlessis}
         {A partition proof of the Borodin--Kostochka conjecture}

\section{Introduction}\label{sec:intro}
In 1977, Borodin and Kostochka~\cite{BK} conjectured that if
$\chi(G)\ge\Delta(G)\ge9$, then $G$ contains a $K_{\Delta(G)}$.
On December 22, 2026, we verified our first proof of the full
conjecture in Lean~\cite{first}. Only then did we learn that
Wang had posted a proof two days earlier~\cite{Wang}. The two arguments
use closely related partition potentials and different endgames.
This paper gives our second proof, also verified in Lean~\cite{bkdb}.

It will be convenient to prove the following form.

\begin{theorem}\label{main}
Let $k\ge9$. If $\Delta(G)\le k$ and $G$ contains no $K_k$, then
$\chi(G)\le k-1$.
\end{theorem}
Taking $k=\max\{\Delta(G),\omega(G)+1\}$ gives the usual bound.
\begin{corollary}
If $\Delta(G)\ge9$, then $\chi(G)\le\max\{\omega(G),\Delta(G)-1\}$.
\end{corollary}

The difficulty is already present when $k=9$. To see why one
might try a partition, suppose we choose $X,Y$ partitioning $V(G)$
so as to minimize $|E(G[X])|+|E(G[Y])|$. Moving a vertex shows
that both parts have maximum degree at most four. Unfortunately,
one part might contain a $K_5$. Forbidding $K_5$'s in both parts
changes the situation in an interesting way. A vertex with five
neighbors in its own part can no longer be moved if its other four
neighbors induce a $K_4$. But we can try interchanging it with
one of those four vertices.

Our starting point is the partition method of Lov\'asz, Catlin and
Mozhan~\cite{Lovasz,Catlin,Mozhan}, in the form developed by Rabern~\cite{RabernRegular,RabernPartitions,RabernDegree}.
Compare the vertex moves of Cranston and Rabern~\cite[\S2]{CRbig}
in a Mozhan partition, the swaps in the $(2,2)$-partitions
of Kostochka, Rabern and Stiebitz~\cite[\S4]{KRS}, and
Rabern's vertex shuffle~\cite[Chapter 3]{Thesis}.
Here $9=1+4+4$. We relax the condition on each part to
forbidding a five and charge for each vertex left out.

The following observation motivates our choice of exchanges.
Let $J$ be a $5$-critical
subgraph of $G[X]$ and suppose we exchange a vertex $x$ of degree
five in $J$. Put $A=V(J)-x$. Suppose $A$ stays in $X$ until a $5$-critical
subgraph $K$ of the new $G[X]$ meets $A$. Put $S=A\cap V(K)$.
If $d_{A\cup V(K)}(v)\le d_J(v)$ for all $v\in S$, then
\[
       e_K(S,V(K)\minus S)\le |S\cap N_J(x)|.
\]
Indeed the $d_{J-x}(v)$ old neighbors of $v$ still occupy places in $A$.
If $K$ is not contained in $A$, it must contain at least
four neighbors of $x$, since every $5$-critical graph is
$4$-edge-connected. It suffices to keep two of the five out of $K$.

The proof of Lemma~\ref{return} allows for the extra edges at
vertices of degree four. Two different problems arise. A copy
of the graph $O_5$ in Figure~\ref{fig:nine} can persist under
every exchange we have allowed. We show that letting either of
its two vertices of degree five move gives too many ways to complete a fixed set
of seven vertices.
For the other critical graphs the problem is to choose the two
neighbors simultaneously. We grow disjoint paths one at a time. A bad
pair of choices would extend a path we had finished.

In comparing the two proofs we found that the cut argument
above shortens Wang's endgame~\cite[\S\S7--8]{Wang}. In turn,
his method of counting representatives~\cite[\S6]{Wang} led us
to a different treatment of $O_5$ in our proof. We combine these
ideas with a choice of exchange partners that avoids the matching
argument in~\cite[Theorem 5.5]{Wang}.

For an outline of the proof, see Appendix~\ref{sec:skeleton}.
Its numbered steps give the logical dependencies and refer back
to the lemmas used. Appendices~\ref{sec:local} and~\ref{sec:density}
give the local coloring arguments and the density bound.
Section~\ref{sec:remarks} asks whether a structural result on
$5$-critical graphs could shorten the proof.

\subsection{Notation}
All graphs are finite and simple. We write $|G|=|V(G)|$ and
$e(G)=|E(G)|$. For $X\subseteq V(G)$, put
$N_X(v)=N_G(v)\cap X$ and $d_X(v)=|N_X(v)|$. When the underlying
graph is clear, we use a vertex set also for the subgraph it
induces. Write $X+x=X\cup\{x\}$ and $X-x=X\minus\{x\}$.
We say $x$ \emph{sees} $y$ if $xy\in E(G)$, and \emph{misses}
$y$ otherwise. A \emph{completion} of a clique is a vertex
adjacent to every vertex of the clique. We often call a clique
of order four, five or six a \emph{four}, \emph{five} or \emph{six},
respectively.

We use Hall's theorem~\cite{Hall} for finite lists. Distinct representatives
can be chosen if each subfamily has union at least as large as
the subfamily. Induct from the empty family.
If a proper nonempty subfamily has equality, choose its
representatives and delete them from all remaining lists.
Apply induction again, adjoining the tight subfamily to check
each required inequality. Otherwise choose any member of one list
and delete it from the others.

\section{Critical graphs and partitions}\label{sec:critical}
Throughout Sections~\ref{sec:critical}--\ref{sec:census}, let $G$
be a counterexample of minimum order to Theorem~\ref{main} with
$k=9$. We may color \emph{any} smaller graph of maximum degree
at most nine without a $K_9$. In particular, we may first
delete some vertices and then put in new edges, provided we check
both bounds. Also $\delta(G)\ge8$, by restoring a single vertex.
This use of smaller graphs is related to the child order of Cranston
and Rabern~\cite[Definitions 3 and 4]{CR}. We need no minimality
among graphs of the same order.

A \emph{witness} on $X$ is a subgraph of $G[X]$ minimal under vertex
and edge deletion among graphs that cannot be $4$-colored. Call
any such minimal obstruction \emph{critical} (that is, $5$-critical). It need not be induced.
The distinction between its edges and the edges of $G$ is important.

\subsection{Separations in critical graphs}
A critical graph $J$ has minimum degree four. It is connected and
has no cut vertex, since colorings can be permuted to agree at one
vertex. For disjoint sets write $e_J(A,B)$ for the number of edges
between them. Every nontrivial cut satisfies
\begin{equation}\label{cut}
 e_J(A,V(J)\minus A)\ge4.
\end{equation}
Indeed color the shores separately. Each crossing edge forbids
only six of the 24 permutations of four colors.

\begin{lemma}[Separating pairs]\label{pair}
At a separating pair $x,y$ of a critical graph there are just two
shores besides the pair. The pair is nonadjacent. On the first side
all $4$-colorings identify their colors, on the second all
distinguish them. Adding $xy$ on the first or identifying $x,y$ on
the second gives critical graphs. The two ends have no common
neighbor on the second shore.
\end{lemma}
\begin{proof}
A clique separator allows gluing. Otherwise each component with
the pair allows equality or inequality or both. Two incompatible
components suffice for failure, so minimality gives exactly two.
On the equality side deletion of any old edge permits inequality
by coloring the whole graph minus that edge. The dual argument
on the other side gives equality. This last test excludes a common
neighbor, since either of two parallel edges after identification
could be spared. Deletion of the new edge on the first side is
allowed by construction, and there are no isolated vertices.
\end{proof}
Call the two sides the \emph{edge side} and the \emph{split side},
respectively. A \emph{shore} excludes the two ends. The resulting
critical graphs are the edge and split children.

An \emph{Ore composition} reverses this operation. Delete an edge
of one graph, split a vertex of another into two nonadjacent vertices
partitioning its neighborhood into two nonempty parts, and identify the two split
vertices one-to-one with the ends of the deleted edge. A graph
built from $K_5$ by these compositions is \emph{Ore}. Such a graph
cannot be $4$-colored. Inductively the edge side forces the ends
alike (else restore the edge), the split side different (else
identify them). Write
\[
  \rho(J)=9|V(J)|-4|E(J)|.
\]
In a composition, add the two potentials and subtract five. Ore
graphs therefore have potential five. We prove in Appendix~\ref{sec:density}
the following density estimate of Kostochka and Yancey~\cite[Theorem~6]{KY}.
\begin{equation}\label{density}
 J\text{ critical and non-Ore}\quad\Longrightarrow\quad \rho(J)\le2 .
\end{equation}

For the following degree calculation compare Wang~\cite[Lemma 3.10]{Wang}.
For $\Delta(J)\le5$, call vertices of degree four \emph{low} and
those of degree five \emph{high}. Then $\rho$ is the number of lows
minus the number of highs. In Lemma~\ref{pair} each end has at
least three neighbors on the first shore, since otherwise it can
be recolored alone. By \eqref{cut} both ends have exactly three
there and two on the other shore, and both are high. The children
again have maximum degree at most five. A triangle of lows with
two common nonadjacent neighbors $x,y$ is called a \emph{terminal
triangle}, with \emph{tips} $x,y$. Its tips form a separating pair, since a
critical graph on those five alone would be complete. The triangle forces equal
colors,
so we can remove it and identify the tips by Lemma~\ref{pair}, obtaining a low. This
removes four vertices and nine edges, preserving $\rho$.

\subsection{A minimum partial partition}
We use the potential of our first proof~\cite[Part IV]{A353}.
The extra unit charged to a tree of fours will allow us to choose
which vertex to displace when an insertion makes a five.
Consider disjoint sides $X,Y$ containing no five. Vertices on neither
side are \emph{vacant}. A \emph{counted tree} is made from disjoint
fours, each extendible to a five in $G$, by connecting them by single
edges in a tree pattern, with no further edges. A single such four
counts. Let $t(S)$ be the number of components of $G[S]$ of this
form. Wang~\cite[Lemma 3.1 and (4)]{Wang} counts all tree components
of fours, including those with a four that lies in no five of $G$.
For the corresponding exchange rules see~\cite[Lemmas 3.3 and 3.4]{Wang}.
Minimize
\begin{equation}\label{cost}
 f(X)+f(Y)+5|V(G)\minus(X\cup Y)|,\qquad
 f(S)=|E(G[S])|+t(S).
\end{equation}
Call a pair attaining this minimum \emph{primary}. Write
$g_S(v)=f(S)-f(S-v)$. A vertex $v\in S$ is a \emph{release}, or \emph{releases},
if $g_S(v)=5$. This is a property of the whole side.

\begin{lemma}[Saturation]\label{saturated}
In a primary pair every vacancy sees at least four vertices on
each side. At four they form a clique. If the vacancy can be filled on a side without creating a
$K_5$, it has exactly five neighbors there. The insertion neither
meets nor creates a counted component.
Every deletion saves at most five. At equality its vertex has
five side neighbors and an opposite four.
In every witness the maximum degree is at most five, every high
is a release, and every omitted side edge with both ends in the
witness has two releasable low ends.
\end{lemma}
\begin{proof}
A feasible insertion must cost at least five. It creates at most one
counted tree. If it creates one at degree $d$, at least $d-3$ old
trees are consumed, one on each bridge out of the new vertex.
Thus the gain in that case is at most four. The degree cap now
proves the insertion statements, since a blocked insertion makes a
five. Vacating a vertex costs $5-g_S(v)\ge0$.
At equality the resulting pair is primary, and restoring $v$ is
a feasible insertion. It uses five edges, leaving just four opposite.

Let $W=V(J)\subseteq S$. A counted tree is $4$-colorable
by permuting colors across bridges, so cannot contain $J$. For $v\in W$, the connected graph $J-v$ lies
in one component of $S-v$. If counted, this component costs at most
one unit, and every other component newly counted costs an extra
edge at $v$. So $g_S(v)\ge d_J(v)-1$. Even six contacts are impossible,
since equality at five would give side degree five. If $J-v$ fits in one node, minimum degree
four forces a five. Otherwise take the end nodes of the
smallest subtree spanning $J-v$. Each contains all four vertices of
its node in $J-v$ since at most one vertex has an exit
in $J-v$ and every vertex there needs three neighbors.
Indeed a lone vertex cannot suffice, and a second vertex without an
exit needs all three others.
At least three in each must see $v$, again impossible.

Thus the component containing $J-v$ is uncounted. Every edge from
$v$ into it counts in full towards $g_S(v)$. Every other incident
component contributes its number of contacts less at most one.
This proves the assertions, including the one about omitted edges.
\end{proof}

In particular the neighbors $Q=N_Y(x)$ of a release $x\in X$
form a four called its \emph{support}. An exchange of $x$ with
$w\in Q$ replaces the two sides by $X-x+w$ and $Y-w+x$.
The second side maps homomorphically to $Y$ by $x\mapsto w$ with
all old vertices fixed. Thus any $4$-coloring of $Y$ survives.

\subsection{Local facts about cliques}
We collect the geometry used below. Appendix~\ref{sec:local}
gives the proofs from minimum order. Call a vertex \emph{large}
if it lies in a seven.
For the eight and triangle bounds compare Cranston and
Rabern~\cite[Corollary 2.11 and Lemma 2.16]{CR}.
\begin{enumerate}[label=\textup{G\arabic*},leftmargin=2.25em]
\item\label{g:miss} An outsider missing at least two members of a clique sees at
most three of its members. Outsiders missing just one member of a clique of size
at least five all miss the same member. This also holds for two
adjacent outsiders at a four.
\item\label{g:tri} An eight has at most one contact from any outsider.
A triangle has at most five common neighbors.
\item\label{g:large} Every five through a large vertex lies in a seven.
Intersecting sevens lie together in at most eight vertices, in a
clique or a clique minus one edge. A seven and a five cannot meet
in exactly one, two or three vertices.
\item\label{g:tip} If a four has two nonadjacent completions,
no edge from a completion to the four belongs to a second five
whose three additional vertices are outside this six-vertex set.
\item\label{g:wing} For a five and six meeting in an edge, the
ends are true twins (equal closed neighborhoods). The two wings
are anticomplete. The ends have just one neighbor outside the
union, and it sees at most one wing vertex. At intersection three, if the six contains no large vertex, the wings are anticomplete. The six exterior contacts
of the central triangle are distinct and miss both wings.
\end{enumerate}

\section{Filling a partition}\label{sec:vacancy}
The point of paying for trees is that a blocked insertion can be
turned into another vacancy without increasing the cost. We need
some control over \emph{which} vertex becomes vacant.

\subsection{Turning a five}
In a five $F$ call $u$ \emph{permitted} if every vertex outside
$F$ seeing $F-u$ also sees $u$. By G1 at most one member fails.
Permission transfers between fives through $u$ whose union is a
clique. Indeed a counterexample to permission sees four in the
union and must miss just $u$.

Let $x$ be vacant, $S$ a side, and suppose $L=S+x$ contains a five.
Call a deletion of $u\ne x$ a \emph{turn} if $L-u$ is five-free,
$f(L-u)=f(S)$ and $u$ is permitted in every five of $L$.

\begin{lemma}[Turning rule]\label{turn}
For any five $F\subseteq L$ one of the following holds.
\begin{enumerate}
\item $F$ is unique and $g_L(x)\le4$. Every permitted member
of $F-x$ gives a turn. No other four on $S$ meets $F-x$.
\item There is a turn with $u\in F-x$ and $g_L(x)=g_L(u)=5$.
Each end, when vacant, has five neighbors on the changing side
and a four on the unchanged side.
\end{enumerate}
In either case $x$ completes every extendible four on $S$ containing
the departing vertex. In the first case equal cost holds even for
a departure failing permission.
\end{lemma}
\begin{proof}
First let $F$ be unique. For each $v\in F$, feasibility and
minimality give $g_L(v)\le g_L(x)\le d_S(x)\le5$. Inspect the
components of $L-F$ touching $F$. A counted tree attached once
contributes zero to every deletion. Call the other components
exceptional. For an exceptional $C$ put $\eta_C(v)=1$
if $C$ is counted and all its contacts with $F$ are at $v$, and zero
otherwise. Let $\delta_v$ indicate that the component of $F-v$ in $L-v$
is counted. Then
\[
 g_L(v)=4+\sum_{C\ \mathrm{exceptional}}\bigl(d_C(v)-\eta_C(v)\bigr)-\delta_v.
\]
Indeed the component of $F$ was uncounted and any detached component
must have had all its contacts at $v$. The last
subtraction occurs precisely if all remaining attachments are
counted trees attached once, since $F-v$ must then be one node.

Each incident exceptional component contributes at least one before
the last subtraction. If a vertex incident with one saves at most
four, the last subtraction must occur. Hence there is just one
exceptional component, either uncounted and attached once or counted
and attached twice. In the counted case the second contact may be
elsewhere on $F$. Deleting either incident vertex then leaves just
one contact. In all cases the incident vertices save $4+1-1$,
the others $4+0-0$.
With no exceptional component they save three. In these cases a
distinct overlapping four on $S$ would need at least three contacts
from a single component, impossible. Otherwise precisely the vertices
incident with exceptions save five. Each has degree five in $L$,
by making it vacant and using the opposite lower bound four.
There must be another such vertex besides $x$, since one exceptional
edge at $x$ alone gives the ordinary case just considered.

If several fives occur, $N_S(x)$ is a five minus one edge. Deleting
any of the four common vertices restores feasibility. Their five
contacts lie after deletion in a component with overlapping fours,
which cannot be counted. Every other counted component lost from
the saving consumes an extra edge. Thus deletion saves at least five at all four vertices.
It saves at most $g_L(x)\le5$ by minimality. Making each vacant
now bounds its degree in $L$ by five.

In either cost-five case a departure $u$ as above is permitted.
An outsider seeing $F-u$ but missing $u$ sees $x$, and cannot be
on $S$ by feasibility after deletion. Since $x$ already has five neighbors in $S$ and four
opposite, the outsider belongs to that opposite four. Now $F-u$ has two nonadjacent completions, and the
edge from $x$ to the outsider lies in a second five with three
new vertices, contrary to G4.

Finally let $R$ be an extendible four through $u$ on $S$. In the
multiple case all neighbors of $u$ in $L$ lie in the six and $x$
sees them all except itself. In the cost-five unique case $R$
uses at least three members of $F$, since $u$ has only one exit.
At exactly three, all three meet the same exceptional component
and hence can be made vacant at cost five. Unless $x$ itself
completes $R$, its completion is across, since one of the three
can be vacated and then has no spare incidence. The three opposite
fours meet at this completion and so coincide by the first case
(applied on the unchanged side at four contacts). The three vertices
then have six common neighbors, four across and two in $F$,
contrary to G2.
\end{proof}

In particular a support meets no other four on its side.
We call this \emph{rigidity}. Swapping
a release $x$ with $w$ in its support gives another primary pair
exactly when $X-x+w$ is five-free. Vacate $x$, turn the opposite
four at equal cost, then insert $w$. Lemma~\ref{saturated} applies
to the last insertion. The reverse release has support $Q-w+x$.

\subsection{Carriers}
For every extendible four $Q$ put
\[
 D(Q)=Q\cup\{v:Q\subseteq N(v)\}.
\]
Call $D$ its \emph{carrier}, and write $U(D)$ for the vertices of
$D$ seeing all the others. If $Q\subseteq S$, then $D\cap S=Q$.
Thus represented carriers on each side form an antichain, all
four occupants belong to $U(D)$, and $5\le |D|\le8$ by G2.
A policy specifies, for each side and each possible carrier,
whether to record it when represented. A four is recorded if its
carrier is recorded on its side. The family of their supersets on each side will be
called the upper set. Its minimal members recover the records.

Call a represented four \emph{activated} if the vacancy
completes it. At a turn, every affected extendible four replaces the departing vertex by the
vacancy. The replacement carrier is contained in the old one by
permission. If the old carrier was a clique it stays unchanged.
Thus when recording everything, a turn preserves recorded clique
carriers and can only enlarge the upper set.
Indeed if $u$ leaves $R$ for $x$, any new completion other than
$u$ sees $R-u+x$, hence also $u$. Conversely every old completion
other than $x$ survives if it sees $x$.

\begin{lemma}[Filling]\label{filling}
A primary pair with no vacancies (a \emph{filled} pair) exists. More generally suppose one vacancy
is allowed to move and that throughout the search each activated
four and its replacement are recorded. One can fill this vacancy
while retaining the recorded clique carriers and enlarging the
upper set weakly.
\end{lemma}
\begin{proof}
Freeze all other vacancies. Among primary pairs with these vacancies
and one more, impose the retention requirements and maximize the
size of the upper set. From this point every turn preserves all records.
Indeed each lost representative has a recorded replacement with
smaller or equal carrier, so neither the required clique carriers
nor any member of the upper set can be lost. Equality of upper
sets recovers the records. Feasible insertion preserves old represented fours
and ends the search.

Let $H$ consist of all locations of the moving vacancy reachable
by turns from this maximum, including its starting vertex. Allow
turns even when insertion is possible. Every turn exchanges two members of $H$. For each side $S$, group them by the set
of records on $S$ containing them, called their \emph{key} there.
A nonempty key at a vacancy supplies a represented four
completed by that vacancy. Conversely if insertion makes a five,
its four is activated and hence recorded. At each turn the exchanged vertices have identical keys on
the changing side, since each record keeps four occupants. Thus the
number of occupants in each group on its defining side is constant.
Every member of a nonempty-key group belongs to $U(D)$ for each
carrier $D$ in its key. Indeed make it vacant and turn it into
that side. There it is an occupant.

For the count below, inside and outside always refer to the
side defining the group. Outside includes the moving vacancy.
A member is \emph{shared} if both keys are nonempty. When vacant
it completes two disjoint fours. Hence it is not large by G3
(the two sevens would need nine places). For a group containing
such a member, $|U(D)|\le6$. At most two members are off the
defining side, as four places are already occupied.

\emph{In a group consisting of shared vertices, at least as many
members are on the defining side as off it.} If there are fewer
than three on it, make a member vacant. The first alternative of
Lemma~\ref{turn} would give at least three occupants, so both
ends of a turn are tight as in its second alternative. A further
member off the side lies across and sees the exchange five, by
universality. The opposite fours of the two ends contain it,
hence coincide. The exchange five plus this member and the
opposite four plus the two ends are sixes meeting in three vertices,
contrary to G2. At least one occupant exists by the turn itself.

If no turn sequence permits insertion, all members of $H$ are shared.
Sum the italicized inequality over the groups on both sides. We
obtain $|H|-1\ge |H|+1$, since the moving vacancy counts twice
outside and each other member once inside and once outside.
This proves the lemma. Record everything and repeat to fill all vacancies.
\end{proof}

\subsection{The choice of records}
In a filled primary pair maximize the number of represented
six-vertex carriers that are cliques. Omit a five on one side exactly
when its union with such a six on the other has size at most eight.
Freeze this policy. Keeping all initial recorded clique carriers,
maximize the upper set by cardinality. Fix the resulting records and
consider all filled primary pairs with these records. The supporting
sixes persist and their number cannot grow, so the omission test
can always be read in the current partition.

A release $x$ is \emph{clear} if it belongs to no recorded four
on its own side $X$. Its opposite carrier $D=D(Q)$ is recorded.
Indeed if omitted, the supporting six and $D$ fit into the eight
places used by their disjoint occupied fours. Thus $x$ lies in
the supporting four, impossible.

Delete a clear release. All records survive. In the one-vacancy
maximization of Lemma~\ref{filling}, activated fours and their
replacements cannot be omitted. The two occupied fours before
the turn already exhaust the eight places, with no room for the
vacancy in the activated five. For a proposed replacement omitted by the frozen policy,
its five contains the old four and the vacancy, giving the same
contradiction. The supporting six is on the unchanged side. A strict improvement
would therefore survive filling, contradicting the full maximum.
Thus the deletion itself is a maximum. Turn $x$ into $Q$.
As an occupant it is universal in the unchanged $D$, or equivalently
permitted in $Q+x$.

\subsection{Exchange partners}
Read the records in any one reference partition. A vertex with just
one record, say $D$ on $Y$, is a \emph{player} of row $(X,D)$ if
it belongs to $U(D)$ and is permitted in a five inside $D$ containing
it. Each clear release $x$ is a player. On $Y$ every record containing
it must use $Q$, and on $X$ there is none. Conversely a release
with this row name is clear. Every release, even if not clear, is
universal in its opposite carrier. For if it is in a recorded four $A$,
any completion $w$ of $A$ lies in $Q$. A completion of $Q$ missed
by $x$ would lie outside $A$, giving G4 on the edge $xw$.

\begin{lemma}[Private partners]\label{private}
For a clear release $x$, each player $w\in Q$ in its row can
replace it while keeping the records. Conversely every $w\in Q$
permitted in $Q+x$ with $X-x+w$ five-free belongs to that row.
\end{lemma}
\begin{proof}
A player is permitted by transfer since $Q+x$ is universal in $D$.
If $w$ completes a four $R$ of $X-x$, this would give it another
record unless the carrier of $R$ is omitted. In that case the
supporting six across must contain $w$ in its four occupants, by
the eight-place count. It is therefore $D$. But $x\in D$ would
have to be in $R$, impossible.

Conversely the swap is primary. The only opposite four affected
is $Q$, and the replacement carrier equals $D$ by permission
and universality of $x$. No own record breaks, so maximality
fixes the records. In a swap preserving the records the two vertices
have identical record memberships, since each record keeps four
occupants. Thus $w$ has the correct name, is universal as an occupant,
and passes the permission test.
\end{proof}

Let $p,q$ count the players of a row on $X,Y$ respectively.
Set $\epsilon=1$ if $D$ itself is a five with every member
permitted, and $\epsilon=0$ otherwise. Write $t_+=\max\{t,0\}$. Restrict the family further by minimizing
\[
                 \sum_{\text{rows}} (p+1+\epsilon-q)_+ .
\]
The swaps just proved leave every term unchanged.

\begin{lemma}[Supply]\label{supply}
At a clear release the number $q$ of partners satisfies
\[
\begin{array}{c|cccc}
 |D|&5&6&7&8\\\hline
 q\text{ at least}&p+1+\epsilon&p+1&3&4 .
\end{array}
\qquad\text{Also}\qquad 1\le p\le |D|-4.
\]
\end{lemma}
\begin{proof}
For $|D|\ge7$ every insertion works. Otherwise a blocking five
through $w\in Q$ meets $D$ again at $z$ by degree nine. It meets
the six $Q+x+z$ precisely in $w,z$. By G5 these are twins.
A further carrier vertex sees $z$, giving a seven through $Q+x$.
A blocking five meets this seven in at most three places since
$Q-w+x$ is unavailable, contrary to G3. At most one occupant
fails permission. At size eight an outsider missing just $w$ in
$Q+x$ sees $Q-w$, giving three universal vertices on nine, impossible.

For $|D|\le6$, suppose $q\le p+\epsilon$. Delete $x$ and repeat
the vacancy walk. Count only shared vertices. In any nonempty-key
group with a member able to fill the other side, fix a carrier $D$
in the key and use its own $p,q,\epsilon$. Write $i,o$ for the
numbers of shared members on and off its defining side just after deleting $x$.
Here $p,q$ refer to the original filled position, $q$ on the
key side and $p$ opposite.
Then
\begin{equation}\label{accounts}
 i+q\ge3+\epsilon,\qquad o+p\le |U(D)|-4 .
\end{equation}
Indeed make that member vacant. The tight alternative is impossible
because the other side is open. At least three occupants can turn,
all four in the bonus case. The total occupancy of the group is
constant. At the start each of its nonshared occupants is a player
of this row. To see this, make it vacant and fill the other side.
The records persist by maximality, and the reverse deletion is
clear with that unique opposite record. For the second inequality
the shared members outside and the private players on the release
side use distinct universal places beyond the four occupants,
including the original vacancy when applicable.

The starting group has $i>o$ by \eqref{accounts}, since
$i-o\ge 7-|U(D)|+\epsilon+p-q\ge1$. The vacancy
is private. Summing over groups on both sides gives a group with
$o>i$. By the proof of Lemma~\ref{filling} it has an opening.
Here an opening means a member with empty key on the other
side. The group has a shared member $w$ since $o>0$. This gives $|U(D)|\le6$.

When $|U(D)|=6$ all four occupants are reachable. Indeed vacate
$w$. Its five across contains $w$ and avoids the four
occupants of $D$, so meets $U(D)$ in one or two vertices. At two,
G1 and G5 imply that any outsider sees at most three of the six
(the common extra neighbor sees at most one wing vertex, and
the common edge has no other neighbors). At one, test permission
of $z\ne w$ on a five of $U(D)$ containing both. An outsider
missing just $z$ sees $w$, whose nine contacts are exhausted by
the two cliques. It belongs to the opposite five, contradicting G4
on its edge to $w$. Permission transfers inside $U(D)$. Thus at
an opening all four occupants can turn except possibly $w$ itself,
already reachable. Hence $i+q\ge4$.

If $|U(D)|\le5$ then $o>i$ forces $o=1$ and $i=p=0$.
If $|U(D)|=6$ use $o+p\le2$ and $i+q\ge4$. In the latter case $i+p\le1$ and
$\epsilon=0$. Either way $q\ge p+3+\epsilon$. Fill at this opening. A turn cannot move a
private player on its release side since its key there is empty.
Thus only the original row and the receiving row change their
outside counts, by $-1$ and $+1$. These rows differ since the starting
group has $i>o$. Moving one player from outside to inside reduces
$p+1+\epsilon-q$ by two, and the reverse change adds two. The first summand strictly decreases and the other stays
zero, a contradiction.
\end{proof}

\section{Separation of supports}\label{sec:selection}
Our aim here is the separation in Wang~\cite[Theorem 5.5]{Wang}.
We prescribe sides in pairs, balancing the prescriptions separately
in each of a family of classes.
Call an edge \emph{bare} if it belongs to no five. Every bare
neighbor of a release lies on its own side. We shall prescribe sides
for some vertices, always in pairs on opposite ends of a bare edge.
Such a prescription, or \emph{hold}, protects itself. Neither end
can ever release while the prescriptions are respected.

\subsection{A second source of partners}
Suppose $x$ releases on $X$, with support $Q$, and is in a recorded
four $A$ on $X$. Take any completion $w$ of $A$. It lies in $Q$.
The pair $x,w$ has mutual permission. For example, a vertex missing
$w$ and completing $Q-w+x$ lies outside $A$, so G4 applied to
the two tips at $Q-w+x$ excludes $A+w$. Interchange the roles
for the other direction. The same argument makes $w$ universal
in $D(A)$ and $x$ universal in $D(Q)$.

\smallskip\noindent\emph{Insertion.}
In fact $w$ can enter $X-x$. Suppose it completes a four $S$ there.
Counting neighbors of $w$ gives $|S\cap A|\ge2$. At three the
extra vertex of $S$ misses $x$ and G4 at $A-x+w$ excludes $Q+x$.
At two, delete one common vertex $u$ on $X$. The two remaining
triangles meet at the other common vertex. Their component cannot
be counted, for triangles meeting in a counted tree lie in a single
node. So five contacts count in full and $u$ releases. Both common
vertices thus complete $Q$ by rigidity at $w$. This gives a seven.
For a large $w$, G3 puts $A+w$ and $Q+x$ in sevens confined to
$A\cup Q$, and every five through $w$ stays there, impossible for
$S+w$.

\smallskip\noindent\emph{Simultaneous replacement.}
Suppose that $x$ is large or has a bare neighbor on $X$.
In the large case confinement makes $A$ unique. Otherwise any
other extendible four $B$ on $X$ through $x$ meets $A$ in three
vertices, since the bare neighbor uses the fifth place. Let $z$
complete $B$. If $w$ fails to complete $B$, then in the five
$(A\cap B)+w+z$ the vertex $w$ fails permission. By G1, $z$
completes $A$. But the six $A+w+z$ meets $Q+x$ in a triangle
and the extra member of $B$ sees four of that six, contrary to G5
(an outsider seeing a center sees nothing else in the union).
Thus every affected four can use $w$. Mutual permission preserves
both carriers exactly, as it does at every such four. On the other
side only $Q$ is affected. Maximality preserves the records.

\subsection{Indices}
Give nonplayers their complete lists of record memberships as index.
Give players their row name, with one refinement. In a clique six
$D$ containing no large vertex, look for a triangle $C=D\cap L$
with $L$ a five. If found, distinguish $C$ from $D\minus C$.
This division is independent of the choice up to interchanging
the parts. Indeed a second such triangle meeting $C$ cannot use
a five extending outside $D\cup L$, by G5 at the common center.
The wings are anticomplete, so the triangles agree. No member of
$C$ sees a triangle outside $D$, by the same description.
Here and below a large member of a six implies all are large by
G3 and the clique intersections in Appendix~\ref{sec:local}.

For the exchange just constructed, the two vertices have identical
memberships. If $D(Q)$ is recorded they are nonplayers, so the
row score stays unchanged. If omitted, $x$ is nonlarge by G3 and a backing clique six $K$
contains the four on $X$ through $x$ and two members of $Q$.
These two with $x$ form its center at $Q+x$. Indeed the two
occupied fours exhaust the eight places. G5 excludes another own
four through $x$ (the wings miss one another and no outside
neighbor can help). Thus $K$ is the only record of $x$, and
the two partners have the same record by replacement. All three
are players there by mutual permission at $A+w$ and transfer.
They form one index, with just $x$ on $X$. In either case the
swap stays in our minimizing family.

\smallskip\noindent\emph{Double completion.}
Suppose $x$ is nonlarge, $A$ is recorded as above, $w$ completes
$A$ and $z\ne x$ completes $Q$. Then $z\notin A$.
Indeed $M=Q+x+z$ is a six by universality. If $z\in A$, the five
$A+w$ meets $M$ in the triangle $x,w,z$. By G5 no further vertex
completes either four. Such a vertex in a wing would have to see
the other wing, and one outside the union would see both $x$ and $w$
by universality. Thus $D(Q)=M$ and $D(A)=A+w$. But their union
has order eight, so the latter record was omitted, a contradiction.
Consequently $M$ and $A+w$ meet in just $x,w$. By G5 these are
twins and $z$ is the only other completion of $Q$. Indeed any
further one sees $x,w$ and three vertices of the wing $M-x-w$,
which is impossible by G5.

\begin{lemma}[Room]\label{room}
If $x$ releases and has a bare neighbor that releases, there is a pool $R$ of
partners opposite, with indices in a set $I$ also covering $x$,
such that, for $P$ all vertices here indexed in $I$,
\[
                    |P|+|I|\le |R|+1.
\]
The same assertion holds without the bare neighbor for a clear
or large release.
\end{lemma}
\begin{proof}
For clear $x$ take its row, using both indices if split.
Here $|P|=p$, $|R|=q$ and splitting occurs only at size six.
Lemma~\ref{supply} suffices. For the omitted case above take the
central triple. Otherwise use the one nonplayer index and take
all completions of $A$. Every member of $P$ completes $Q$.

For large $x$, the two sevens miss at most one edge in their union, giving at least three
completions of $A$. If all four of $A$ complete $Q$, all four
of $Q$ complete $A$.
For nonlarge $x$ with bare neighbor $b$, a second completion of
$Q$ would make $x,w$ twins by double completion. But then $b$
sees $w$ and its support is $Q$ by rigidity, contrary to bareness.
Thus $|P|=1$, and $w$ alone suffices.
\end{proof}

\subsection{Choosing the prescribed vertices}
Sign the two sides $+1,-1$. At each index the \emph{balance} is
the sum of the prescribed signs. Require every balance to lie in
$[-1,1]$ and at least one position to respect all holds.
A conflict is a bare edge whose ends either release together
on a side or each release clearly on that side in possibly different
respecting positions. Both ends are unheld. Conflicts only disappear
as holds accumulate.

We may prescribe opposite sides to the ends in either order whenever
the new balances are allowed. Start where the end $x$ to be sent
across releases. Its bare neighbor is here. If the pool of
Lemma~\ref{room} were all held, after prescription the other side
would have at least $|R|+1$ holds in $I$ against at most $|P|-1$
here. This exceeds the permitted difference $|I|$. So exchange
with an unheld partner.

Call an index \emph{live} if it occurs on a remaining conflict.
Choose as many holds as possible with at most one live index of
balance $1$ and at most one of balance $-1$. The empty set qualifies.

Suppose a conflict remains. If some live index has balance $1$,
take a conflict at that index. Give this end a minus and the other
a plus. If the indices differ, the surplus moves to the other index
or cancels a deficit. Otherwise the balances are unchanged. For a deficit
reverse the signs. If all live balances vanish, take any conflict
in either order. In each case the balances stay in bounds, so we
can add both holds. Since no new index becomes live, the extra condition
still holds, contrary to maximality.

Fix the resulting conflict-free family. We call
its members \emph{selected partitions}.

\begin{lemma}[Separation]\label{sep}
On either side adjacent releases have the same support. Releases
with one support form a clique, called a \emph{group}. Distinct
members of the same group are called \emph{mates}. If one is
high in a witness, the whole group belongs to that witness.
For distinct vertices that can release clearly on this side,
even in different positions, adjacency is equivalent to having
the same opposite carrier.
\end{lemma}
\begin{proof}
An edge of releases belongs to a five, which must meet the other
side. Rigidity identifies the supports. The converse follows from
universality. A high uses every side edge.

Now let $x,y$ release clearly in possibly different positions,
with distinct opposite carriers. In each position the two recorded
fours are disjoint by rigidity at the support. Thus the support
is disjoint from the other carrier, which has only its four occupants
across. If adjacent, both ends are here in both positions,
since an end across would belong to the other's support. Since the edge is not bare, take a five containing it.
Its opposite occupants in the two positions are disjoint nonempty
subsets of the three remaining places. One is a singleton $u$.
The four here must be omitted by clearness, so its backing six
has opposite four containing $u$, necessarily the support. Hence
that carrier has at most three vertices outside the five. But its
four occupants in the other position all lie outside. Again equality
of carriers gives adjacency by universality.
\end{proof}

\subsection{Trials}
A \emph{trial} swaps a clear or large release with one of its
unheld partners just constructed. For $p$ clear releases of one
group we have at least $p-1$ common trials, at least $p$ at
order five. Indeed held partners number at most $|P|-p+|I|$.
If a group of $p$ releases has a large nonclear member $x$,
let $A$ be a recorded four containing $x$ on its side. All group
members belong to $A$ by confinement. They share its two records
and index, as one sees by exchanging each separately with the same
completion of $A$. Again there are at least $p-1$ common trials.
In either case the $p$ releases under consideration and any
chosen common unheld partners form
a \emph{domain}. Its members are universal in the opposite carrier.
Whenever one is a release here and another is across, they still
admit the trial. For players read the same row. For the large case
read the same two records, whose four occupants on each recorded
side determine the current fours. These statements hold also for
subsets of a domain.
In particular the reverse swap is a trial. The entrant releases
by Lemma~\ref{saturated}, the departing vertex is unheld, and the
same records certify the exchange in reverse.

\section{The first return to a critical subgraph}\label{sec:walk}
Compare the recurrence argument of Rabern~\cite{RabernRegular}
and the trials of Wang~\cite[\S7]{Wang}. We stop at the first
move that would disturb a specified set of vertices.
In a selected partition $(X,Y)$ fix the part $X$.
We continue to use $X$ for the first part as the partition changes.
Thus \emph{here} means in $X$ and \emph{opposite} means in $Y$.
Call the nonreleases in $X$ \emph{fixed}.
A \emph{detachable four} in a witness $J$ is a split shore of
four interior vertices at a separating pair, called its endpoints.
Its four edges to the ends force all six internal edges and all
four vertices low. A \emph{move} is a trial $x\to w$ for which
\begin{itemize}
\item $x$ is high in a witness $J$ on $W$ and has a release mate
$a$ in its group, and
\item $x$ is no endpoint of a detachable four in $J$, or $|W|=9$.
\end{itemize}

\subsection{Counted trees}
Any $t>0$ vertices of a counted tree have internal degree sum
at most $4t-4$, at most $4t-6$ for $t\ge5$, and at most $4t-8$
for $t\ge9$ or when some vertex has five internal neighbors.
Induct by splitting at a bridge separating the vertices.
At most two incidences cross. In the last case we may put at least five vertices on one
side (at a vertex of degree five cut off one incident branch
leaving four neighbors). Inside a single node count directly.
Compare throughout with the critical lower bound
\[
                2\sum d_J\ge9|W|-5.
\]

If a counted component of $X-v$ contains a release $y$ of $X$,
it has at least two contacts to $v$. Of the five edges at $y$,
three stay in its node. Each other edge except possibly $yv$ goes
to a separate branch which must touch $v$, else the branch would
be counted in $X-y$ and obstruct release.

Finally, let $x,v\in W$ be distinct. A common neighbor $u$ in $W$ lying in
a counted component of $X-x-v$ releases. Its contacts $x,v$
count in full on deletion, by saturation. So do its three node
mates. Otherwise the remaining triangle lies in a counted component
of $X-u$. Its completing vertex cannot be $x$ or $v$, since that
component misses $W-u$, and the original tree has no second four
at this triangle.

\subsection{The trial test}
In either direction of a trial, every extendible four on the
source side through the departing vertex contains every same-side
completion of its support. For a clear release the four is omitted
and the backing six is the support carrier, by the eight-place
argument in Lemma~\ref{sep}. For a large one use confinement.

\begin{lemma}\label{trial}
For any trial $x\to w$ and \emph{any} witness on $W$,
\[
              v\in W-x,\quad wv\in E(G)\ \Longrightarrow\
              xv\in E(G).
\]
\end{lemma}
\begin{proof}
Suppose $x$ misses $v$. Then $v$ is fixed and low, since a release
seeing $w$ shares the support of $x$. In $X'=X-x+w$ it has the
four witness contacts and $w$. We pay for every counted component
of $X'-v$ touching $v$ by another distinct contact.

If the component misses $w$, use the component itself. Otherwise
$w$ has four neighbors left, so use its one branch off its own
node. The branch touches $v$ by reverse release. Either choice
gives a counted component $C$ of $X-x-v$. If $x\in W$, no common
witness vertex seeing $x,v$ lies in $C$. It would release and see $w$, impossible in a component
missing $w$. In the branch case it completes the reverse support,
so the four through $w$ at the root must contain it, again impossible.

Thus $C$ misses $W$. Indeed if $x\notin W$ a meeting puts all
$W-v$ there by connectivity. For $t=|W|-1\ge5$ this gives
$2\sum d_J\le 2(4t-6+8)<9t+4$.
Otherwise $v$ is low, so $x,v$ cannot separate. Putting all
$t=|W|-2$ remaining vertices there requires $r=d_J(x)+4$
distinct contacts, so $t\ge r$. The internal sum is at most
$4t-6$ if $r=8$, at most $4t-8$ if $r=9$. Adding $2r$ violates
the critical lower bound in both cases.
Indeed $2\sum d_J\le8t+20<9t+13$ for $t\ge8$.

This pays every loss. Thus $v$ releases after the trial, so shares
the reverse support of $w$ and sees $x$, a contradiction.
\end{proof}

\subsection{Persistence}
\begin{lemma}\label{persist}
A move preserves every other release. The fixed set can only shrink.
\end{lemma}
\begin{proof}
Any other release $v$ sees $x$ exactly when it sees $w$
(by separation in one direction and rigidity in the other), so keeps
degree five. We first show that a counted component of $X-x-v$
touching $x$ contains every release mate of $x$ except $v$.

It meets $W$, since $x$ uses every edge. If $v\notin W$, it
contains $W-x$, impossible by the $4t-6$ bound. Otherwise it
contains $W-x-v$ or cuts off a proper shore. In the latter case
$x,v$ are nonadjacent highs. A common contact on the shore would
release, impossible by separation. Thus on the edge shore the
six contacts require $t\ge6$ vertices. Restoring the edge gives
a critical graph with $2\sum d\le2(4t-6+14)<9(t+2)-5$.
On the split shore the four contacts and minimum degree four force
$t=4$ by the same tree bound. Our move therefore has order nine.
The three vertices on the other shore see both ends and cannot
release. This proves the assertion.

If $v$ ceases to release, a counted component of $X'-v$ touches
it. If it contains $w$, then $v$ misses $w$, else $v$ completes
the reverse support and must lie in the root four. Thus there
are two separate branches at $w$. Each touches $v$, else it obstructs the reverse
release at $w$. Each then touches $x$, else it obstructs the old
release at $v$. Both must contain
$a$, impossible.

If the component misses $w$, it touches $x$ by the old release of
$v$. Every mate sees $w$, so $v$ is the only mate. Now $xv$ is
a witness edge, so the component contains all $t=|W|-2$ remaining
vertices. No common contact is possible since it would release and
see $w$. Every remaining high misses both for the same reason.
Write $r=d_J(x)+d_J(v)-2\in\{7,8\}$. Then $t\ge r$.
With an interior high the degree sum is at most $4t-8+2r+2$,
and without one at most $4t+r+2$. In the first case
$2\sum d_J-(9t+13)\le4r-t-25\le3r-25<0$.
In the second it is at most $2r-t-9\le r-9<0$.
\end{proof}

\subsection{The first return}
A \emph{sink} is a mutually reachable class of positions with no
move leaving it. A finite directed graph always reaches one, since
contracting these classes gives an acyclic graph. In a sink the
fixed set is constant by Lemma~\ref{persist}.

\begin{lemma}[First return]\label{return}
In a sink make a move $x\to w$ from $J$. Write $A=W-x$ and
let $L$ comprise the releasing lows of $J$. Choose any releasing members
of its trial domain now here that see the stationary mate $a$
(or are $a$). At some later position, possibly immediately,
there is a witness $K$ meeting $A$ while $A$ is still present,
$x$ absent and all chosen members still able to try $x$.
For $S=A\cap V(K)$,
\begin{equation}\label{returncut}
 e_K(S,V(K)\minus S)\le |L\cap S|+|N_J(x)\cap S|.
\end{equation}
If $J$ is induced the left hand side is at least four.
\end{lemma}
\begin{proof}
Follow a path back. Stop just before a move removes a member of
$A$ or a chosen member, or restores $x$. The authorizing witness
meets $A$. In the last two cases its departing high sees $a$
or equals it, by group separation (for restoration both supports
contain $x$). The chosen members still release, since the fixed set is constant.
Domain trials persist.

For $v\in S$ that releases there are just five places. For fixed
$v$ there are only four places in $A\cup V(K)$. Indeed $K-v$
lies in an uncounted component after deletion, and $A-v$ is
connected since a low cannot be in a separating pair of $J$.
It contains the release $a$. If the two
components differ, $A-v$ contributes at least one additional unit,
even in a counted component by the two-contact observation.
This would give a fifth saving. Thus both remainders lie
in the same uncounted component and every contact counts. Hence
\[
 d_{A\cup V(K)}(v)\le d_J(v)+\mathbf1_{v\in L}.
\] Thus all old edges
except possibly the one to $x$ still use places. Summation proves
\eqref{returncut}. If $J$ is induced, $A$ is $4$-colorable,
so \eqref{cut} applies.
\end{proof}

\section{Critical Ore subgraphs}\label{sec:ore}
For comparison, the independent high case at degree five leads to
$O_5$ in Kostochka, Rabern and Stiebitz~\cite[Theorem 1.8]{KRS}.
See also Rabern~\cite{RabernHigh}. Here the highs can induce
nontrivial cliques. We will need to control their neighbors as well.
Fix a position in a sink. We first consider the case in which a
release with a mate is neither large nor clear.

\begin{lemma}[Blocked member]\label{block}
If a nonlarge nonclear release $x$ has a mate $a$, the support
carrier is the six $D=Q+x+a$. The group is just $x,a$. There
is a twin $w\in Q$ of $x$, and a triangle $T$ outside $D$ with
$T+x+w$ a five. If $x$ is high, $T$ consists of fixed lows of
the witness.
\end{lemma}
\begin{proof}
Take a recorded four $A$ through $x$ and a completion $w$.
Apply double completion with $z=a$. This gives the asserted twins,
the triangle $T=A-x$ and the absence of any third completion of $Q$.
Any release in $T$ would share the support of $x$ by
separation and give a third completion. Thus $T$ is fixed.
If $x$ is high, it uses all its side edges.
Thus the three belong to the witness, and saturation excludes
any missing edge among them.
\end{proof}
We call a nonlarge nonclear release with a mate \emph{blocked}. We also need one observation
about fixed vertices. If $v$ is fixed in a witness on $W$, every
side edge $vz$ leaving $W$ goes to a counted component of $X-v$
with that single contact to $v$. Otherwise, in addition to its four
witness edges, $v$ saves at least one by the calculation in
Lemma~\ref{saturated}. Such a $z$ cannot lie in \emph{any} witness
here, by connectivity and the uncounted remainder in that lemma.

\subsection{Peeling an Ore witness}
The highs induce disjoint cliques by separation. An Ore
witness other than a five has a terminal triangle. To see this, argue by
induction. In the last composition
the two ends are high and become low on restoring the deleted
edge. The edge child is critical by Lemma~\ref{pair}, since
the two graphs used in the composition force incompatible colors
at the pair. It still has clustered highs. If it is a
five, its three interior vertices form the required triangle. Otherwise induct in that child. Its terminal
triangle survives unless it contains an end. Then it contains
both, since they are adjacent lows there and both tips are high.
But now the two nonadjacent tips both see a new high, impossible.

Peel the triangle as in Section~\ref{sec:critical}. The smaller critical graph is Ore by \eqref{density},
since peeling preserves potential five. Its highs are still
clustered. Hence we can build the witness from a five by successive
splits of lows into two high tips, each receiving two old contacts
and the new triangle. The following observations follow by induction on the number of splits.
\begin{itemize}
\item The lows induce disjoint cliques. Above order five every
low sees a high.
\item Adjacent highs have at most one common neighbor. At the
birth of the younger high only its other inherited contact can
be common. Later splits cannot increase the number.
\item An isolated high among the highs has a terminal triangle
and an adjacent pair as its other neighbors. At birth those two
were low neighbors of the same low. Splitting any neighbor
would leave a high neighbor permanently.
\end{itemize}

A releasing low sees one entire high component and no other highs.
Call a low with this property eligible. When the smaller graph still has order at least nine,
eligibility descends. No triangle member qualifies. A surviving low
has an old high neighbor in the smaller graph. Its high neighbors
there are obtained by deleting the new tips from its high neighbors
above, and still form a whole component.
In an Ore witness on nine vertices the four vertices outside
the terminal triangle and tips induce a $K_4$, which we call
the \emph{body}. Its vertices split into two pairs, one adjacent
to each tip. In an Ore witness on more than nine vertices there
is at most one eligible low.
It suffices to check the first split of a nine. If the triangle is split, its
vertex sees both old tips. If the two
nonadjacent highs went to the same new tip, clustering would fail. Each remaining
triangle vertex would then still see the two old tips, and no
body vertex sees a new tip. Neither kind is eligible. If a body vertex
is split, any eligible low descended from the body. It sees a new
tip and its old high, so those highs are adjacent. There is just
one such edge and at most one common neighbor. In particular
every Ore witness of order greater than nine is induced by Lemma~\ref{saturated}.

\subsection{Terminal triangles}
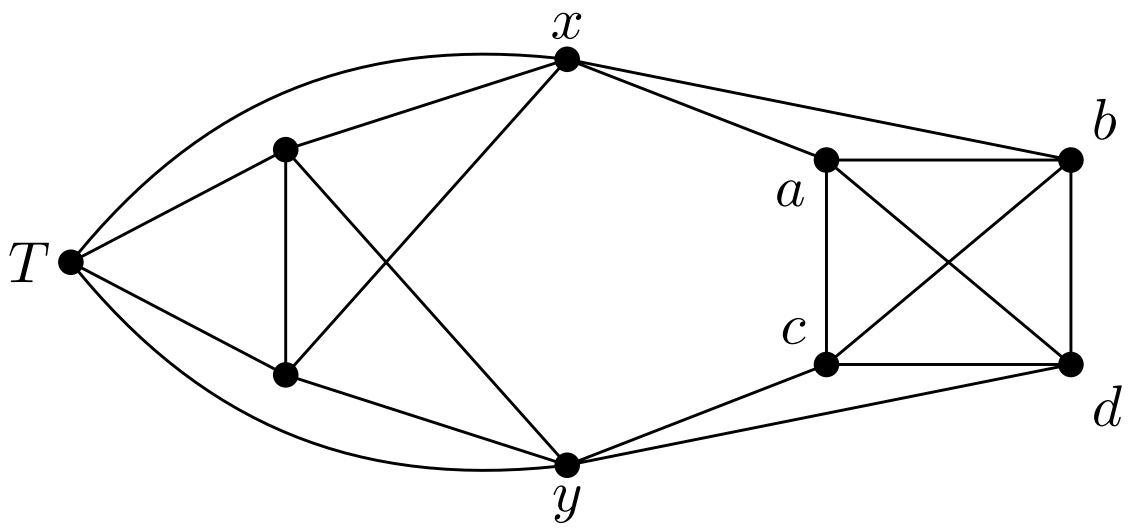
\begin{figure}[ht]
\centering
\begin{tikzpicture}[scale=.98,line width=.55pt,
  dot/.style={circle,fill,inner sep=1.7pt}]
\coordinate (t) at (0,0);
\coordinate (u) at (1.45,.76);
\coordinate (v) at (1.45,-.76);
\coordinate (x) at (3.35,1.37);
\coordinate (y) at (3.35,-1.37);
\coordinate (a) at (5.1,.69);
\coordinate (b) at (6.75,.69);
\coordinate (c) at (5.1,-.69);
\coordinate (d) at (6.75,-.69);
\draw (t)--(u)--(v)--cycle (x)--(u)--(y)--(v)--(x);
\draw (t) to[bend left=29] (x) (t) to[bend right=29] (y);
\draw (x)--(a)--(b)--cycle (y)--(c)--(d)--cycle
 (a)--(c)--(b)--(d)--(a);
\foreach \z in {t,u,v,a,b,c,d,x,y} \node[dot] at (\z) {};
\node[left] at (t) {$T$};
\node[above] at (x) {$x$}; \node[below] at (y) {$y$};
\node[below left] at (a) {$a$}; \node[above right] at (b) {$b$};
\node[above left] at (c) {$c$}; \node[below right] at (d) {$d$};
\end{tikzpicture}
\caption{The graph $O_5$. The tips $x,y$ have a common triangle
$T$ and see complementary pairs in $B=\{a,b,c,d\}$.}\label{fig:nine}
\end{figure}

Let $O_5$ be the Ore composition of two copies of $K_5$ in
which the split vertex sends two edges to each end of the deleted
edge. See Figure~\ref{fig:nine}. Call a witness a \emph{quiet nine}
if it is isomorphic to $O_5$ and none of its vertices of degree
four is a release.

\begin{proposition}\label{orequiet}
Every Ore witness in a sink is a quiet nine.
\end{proposition}
\begin{proof}
Let $J$ be an Ore witness on $W$ which is not a quiet nine. A part contains no
$K_5$, and by the preceding
argument an Ore witness of order nine is isomorphic to $O_5$.

Let $T$ be the terminal triangle in the last split, with tips $x,y$. If $|W|>9$, orient it
so $x$ sees a high $a$, possible since the merged low saw a high.
If $|W|=9$, let $a$ be a releasing body vertex and $x$ its adjacent tip. Only
the pair seeing $x$ can then release, since the
body is complete. The nine too is induced, since extra edges need
two releasing lows.

A clear or large $x$ has a trial by the group count unless $a$
is blocked. In that case $D=Q+x+a$ is a nonlarge six, so $x$
is clear. Its one recorded carrier is $D$. The twin $z$ of $a$ cannot
enter for $x$, since it completes the recorded four of $a$.
Each of $x,a,z$ sees an outside triangle. Thus if the index splits,
the other three places are the center. All partners have one
index and outnumber the players here by Lemma~\ref{supply}.
Since $x$ is unheld, balance leaves at least one partner free.

This trial $x\to w$ is a move. If $|W|>9$, then $x$ cannot be an endpoint of a detachable four. Indeed each of its three triangle neighbors sees two
highs and $a$ is high, leaving at most one possible interior
neighbor instead of two. Now $w$ misses some $t\in T$.
Otherwise $T+x$ is an extendible four. By the observation
preceding Lemma~\ref{trial} it contains the same-side completion
$a$ of the support of $x$, contrary to $a\notin T$. In Lemma~\ref{return} take just $w$, write $A=W-x$
and let $K$ return. The reverse trial excludes $t$ from $K$ by
Lemma~\ref{trial}. All of $T$ is fixed since it sees two nonadjacent
highs. Neither other member can afford to lose $t$ by the capacity
bound. Then $y$ loses three neighbors and cannot occur.

For $|W|>9$ the cut bound \eqref{returncut} reads $4\le1+2$.
For $|W|=9$ the opposite body pair is fixed and disappears with $y$,
since neither has a place to replace the lost edge to $y$.
Each remaining vertex has at most one neighbor in the overlap and
two places outside. Thus $K$ cannot meet $A$.

Hence every such $x$ is blocked. Its recorded triangle is $T$,
since $a$ is outside it and the fifth neighbor misses $T$.

\smallskip\noindent\emph{The two obstructions.}
Use Lemma~\ref{block} with twin $w$ and write $p$ for the other
neighbor of $x$ besides $T,a$ in the witness. Two configurations
are impossible.
\begin{enumerate}
\item If $a$ is also a blocked terminal tip with mate $x$, it
cannot see $p$. Its twin is another member of $Q$, different
from $w$ since $a$ misses $T$. Then $p$ sees two members of
$D\minus\{x,w\}$, contrary to G5.
\item Following Wang~\cite[Lemma 7.6]{Wang}, we use two prescribed
pairs to show that no neighbor $z$ of $y$ outside $T$ in the witness sees
both $a,p$. Indeed take $U=D\cup T+p$. The eight members apart
from the twins are their common neighbors. Delete $U,y,z$.
Prescribe two disjoint equal-color pairs between $T$ and
$D\minus\{x,w,a\}$, giving the two pairs different colors.
As in Appendix~\ref{sec:local} use two joined new vertices.
Here $y,z$ are outside $U$,
since they lie here, miss $x$ in the induced witness, and differ
from the triangle vertices. Each new vertex costs at most $4+4+1$ since the triangle members also lose
$y$. Restore $y$ with $z$ and one triangle vertex blank, then
$z$ with $a,p$ blank. Finish the common neighbors greedily with
both twins blank. Two repetitions leave two colors for the twins.
\end{enumerate}

For $|W|=9$ either neighbor of $y$ in the body gives the second
configuration. For $|W|>9$ undo the last split, calling the merged
low $q$. By Lemma~\ref{block} the group of $x$ was just $x,a$,
so $p$ is low. Any remaining high neighbor of $a$ would also have
seen $x$ by clustering. Thus $a$ is isolated among the highs,
and the lows $q,p$ are adjacent.
Recall that low components are complete. Any common
neighbor of $q,a$ other than $p$ is low, hence sees $p$, and
must go to $y$, the second configuration. If $q$ lies in the
terminal triangle of $a$ we have such a neighbor. Otherwise
its partner in the adjacent pair works unless it is $p$ itself.
Then the triangle of $a$ survives and $a$ is a terminal tip with
high neighbor $x$. Applying the same argument to $a$ gives
the first configuration.
\end{proof}
Neither tip of a quiet nine has a release mate, since it uses all
five of its edges on its own side.

\section{Moving a stationary nine}\label{sec:minimum}
Proposition~\ref{orequiet} leaves one problem. A quiet nine has
two high vertices and neither can initiate a move. In this section
we allow a trial at either of them, without requiring a mate.

\subsection{Exchanges at a tip}
The next argument uses the order-nine configuration of
\cite[Part XIV]{A353}. We give the details since we need the
conclusion before minimizing the number of Ore witnesses.
\begin{lemma}\label{expose}
The only four through $x$ on its side is $T+x$, and it has no
completion in $G$.
\end{lemma}
\begin{proof}
This holds for any quiet nine in the selected family. Write
$B=\{a,b,c,d\}$ with $E=\{a,b\}$ the pair seen by $x$.
The nine is induced and $x$ uses every side edge, proving uniqueness.
Suppose $w$ completes $T+x$. It lies in the support $Q$ of $x$.
The other tip $y$ misses $Q$ by rigidity and separation. Also
$x$ is nonlarge. Otherwise the two fives force the eight places
$T\cup Q+x$ to form an eight or an eight minus an edge. The
former contradicts G2 at $y$. In the latter $y$ sees part but
not all of the common six and has three contacts, contrary to
the independent-tip test in Appendix~\ref{sec:local}.

Let $C$ consist of $x$ and all completions of $T+x$, and let
$V=Q\minus C$. Then $|C|=2$ or $3$, since $T\cup C$ is a
clique. No member of $T$ completes $Q$. Otherwise the resulting
six through $Q+x$ meets $T+x+w$ in three and $y$ sees a center
and two wing members, violating G5.

First suppose only $x$ completes $Q$. Each member of $T$ misses
some member of $V$ and conversely. Delete $T,C,V,y$ and prescribe
equality on one such missing pair. The cost is at most $4+5$,
as the triangle vertex also loses $y$. Restore $y$ with two
triangle members blank and finish the wings with $C$ blank.
The wings have $8-|C|$ vertices and
use at most $7-|C|$ colors. Each center sees at most two
further colors. Failure by Hall requires exactly two, the same
two everywhere, disjoint from the wing colors. In particular
$w$ has a pair $W$ of further contacts whose colors must match
those on $E$.

Either $W=E$ or $W$ is disjoint from and anticomplete to $E$.
Indeed if just one is shared, add an edge between the two others
and repeat. If disjoint and an edge exists, make its end see
both members of the other pair. Each added incidence is paid
by a lost center contact. The prescription and one added edge
are allowed by Appendix~\ref{sec:local}.
Indeed in either test equality of the two color pairs would now
be impossible. In the disjoint case $W\cap B=\varnothing$, since
every member of $B-E$ sees $E$. Keep the exterior
coloring of the smaller graph fixed off $B$. Each member of
$B$ has at least three options, having lost $x$ or $y$ besides
any edge paying for the prescription. From each vertex choose an
option outside the four colors or one used on the opposite pair.
Follow these choices from $a$ until a new color or a cycle.
Shift along the path to the new color or rotate just the cycle.
Every cycle alternates between the two pairs, and a path ending in
a new color starts in $E$.
This changes the color pair on $E$ while $W$ is fixed, impossible.

Thus $W=E$. If $|C|=3$, the six
$T\cup C$ and the five $Q+x$ have center $C$. Both $x,w$ see
$a$, contrary to G5. Hence $|C|=2$. Each of $a,b$ misses at least
two of $V$. Indeed if $a$ sees two, they form a four with $x,w$
with nonadjacent tips $a$ and the third member of $V$. Now $b$
sees $x,w,a$ and must complete the four by the independent-tip
test. The third member sees four of this six so by G1 sees $b$
too, contradicting uniqueness of the completion of $Q$.

There is one other case. A second completion of $Q$ sees $x$
and hence belongs to $E$, say $b$. Then $Q+x+b$ meets $T+x+w$
in the edge $xw$. G5 makes them twins with extra neighbor $a$.
Since $a$ sees $b$, it misses all of $V$, and $C=\{x,w\}$.

In both remaining cases delete $B$ as well. Prescribe equality
on $s,v$ and on $a,v'$ for two distinct members $v,v'$ of $V$
missing $a$ and $s\in T$ missing $v$. The second prescription
costs at most $4+5$ since $a$ loses three mates and both twins.
Use unjoined prescription vertices. If the colors agree transfer
just to $s,v,a$, an independent
triple since $a$ misses $T$ by inducedness. Leave $v'$ blank
in this case. Restore $c,d$ with $b,y$
blank, then $b$ with both twins blank, then $y$ with two triangle
members blank. Greedily finish the common neighbors of $x,w$.
Two savings leave two colors for the twins.
\end{proof}

\begin{lemma}\label{onechoice}
Each tip of a quiet nine admits a trial.
\end{lemma}
\begin{proof}
By Lemma~\ref{expose} every clique of order at least five through the tip $x$
has at most three vertices here. If all partners were held at an
unsplit index, their number would be at most the number of players
here, since $x$ is unheld. Lemma~\ref{supply} forces order at
least seven and equality, with every member here a player.
The carrier is therefore a clique, necessarily a seven. All four
partners insert by the proof of Lemma~\ref{supply}. A forbidden
one would give another five through $x$ missing that partner,
hence a seven through $x$ with at most three opposite members.
This contradicts Lemma~\ref{expose}. So there are four partners against
three players here, impossible.

At a split six the other vertex here sees $x$ and so belongs to
the nine. It sees an outside triangle, either the other three body
vertices or the rest of $T+y$. Hence it is outside the central triple. At least
two central vertices are
across. Each is permitted by G5 (no outsider sees four in the
six), and inserts since a blocking five meets the six in at most
two places, impossible at a center by G5. Indeed at one the
center would need four extra contacts, at two it would see an
outside triangle. Thus these are partners of one index with at
most one possible player here, $x$ itself unheld. Both cannot
be held.
\end{proof}

\subsection{Minimizing the number of Ore subgraphs}
Fix a selected partition and a side $X$. Call a position reachable
if it can be obtained by a sequence of trials on $X$ at vertices
of degree five in a witness. The empty sequence is allowed.
Among the reachable positions minimize
the number $m$ of distinct vertex sets of Ore witnesses.

\begin{lemma}\label{replacement}
At any minimum the Ore witnesses are pairwise disjoint quiet nines.
Each tip has at least two distinct choices of exchange partner.
Every trial at a tip replaces precisely its nine by a disjoint
quiet nine with the entering vertex as a tip.
\end{lemma}
\begin{proof}
From a minimum follow ordinary moves to an ordinary sink. Each Ore
set there is a quiet nine and was quiet all the way back. Indeed
the entrant of an ordinary move releases and has a release mate,
so cannot belong to a quiet nine. Each low of the nine was already fixed by
Lemma~\ref{persist}. The same subgraph was therefore quiet before.
By minimality all Ore sets at the minimum are quiet.

Every outside attachment of such a nine is a single edge to a
counted tree, by the fixed-vertex observation. Hence any witness
meeting it equals it, by \eqref{cut}, inducedness and criticality.
In particular these nines are disjoint.

Suppose $m>0$. Let $x$ be a tip, let $Q$ be its support and
choose any trial $x\to w$ given by Lemma~\ref{onechoice}. No new witness can
meet its remaining eight vertices. Indeed deleting any one vertex
from a witness leaves no bridge. A cut of size $e$ in the remainder
pays for two old cuts, so $2e+5\ge8$. Thus after deleting $w$
if present, the witness must be confined to the eight vertices.
By Lemma~\ref{trial}, $w$ sees there only neighbors of $x$,
missing at least one $t\in T$ by Lemma~\ref{expose}. Mapping $w$ to $x$
pulls back a $4$-coloring of the nine minus $xt$, impossible.

Again walk to an ordinary sink. At least $m$ quiet nines pull
back to the position immediately after the trial. Every one avoiding $w$ was already present before the trial
and avoids the old nine. Hence at most $m-1$ avoid $w$. Exactly one contains $w$, and every witness meeting
that nine equals it. Thus the new position is a minimum too.
The entrant releases, so is a tip. We have replaced exactly one
nine by a disjoint nine.

Now $x,w$ have no common neighbor outside $Q+x$. Such a vertex
would lie here and belong to both nines since each tip uses all
its side edges. A further completion of $Q$ sees $x$ by universality
and $w$ as an occupant, which is impossible.
Therefore $Q+x$ is the entire carrier, and every
member is permitted. Indeed $x,w$ are permitted by clearness
in the two positions, and any outsider missing just another member
sees both. The bonus in Lemma~\ref{supply} gives three partners
before holds, at least \emph{two} after holds.
\end{proof}

\section{Counting representatives}\label{sec:rotation}
The idea of counting representatives is due to
Wang~\cite[\S6]{Wang}. Here each type will consist of two fixed
cliques, with no choice of their vertices once a tip is specified.
\begin{proposition}\label{noore}
From every selected partition one can reach a position with
no Ore witness on the specified side.
\end{proposition}
\begin{proof}
Suppose $m>0$ in Lemma~\ref{replacement}.
Follow all sequences of these replacements from the minimum.
Call a vertex a \emph{representative} if it occurs as a tip
anywhere in this search. Its label is the recorded opposite five.
By Lemma~\ref{sep} distinct representatives see one another exactly
when their labels agree. Each label has just one place here.

Each representative has a unique \emph{type} $(T,B)$.
Indeed all seven vertices of the two cliques stay here. Each sees
one of the two tips, so cannot be a representative since that tip
already occupies its label's one place. Only representatives change sides, so these seven vertices
stay here throughout the search, including before the occurrence
in question. At another occurrence the old triangle therefore determines
the unique four through the tip. The new body four contains its
two old body neighbors, since these are still here. An outside
vertex of that four would have two contacts to the old nine,
impossible by the single attachments. Hence the bodies coincide.
Representatives of one type are independent, since an edge would
extend a tip's four.

Call a type present if \emph{one} representative is here. Every
type is present at the start. Trace an occurrence backwards. When
a tip enters, the other tip of the new nine is already here.
If there are $n$ types, at least $n+1$ representatives start here,
since an initial nine has two of one type. They have distinct
labels. Each label contains at least three representatives by the
two trials. Thus there are at least $3(n+1)$ representatives.
Some type has four.

\smallskip\noindent\emph{Coloring the eleven vertices.}
Take four representatives $R$ of that type including both tips
of one occurrence. Each sees $T$ and a pair in $B$. The pairs
cover $B$. Color the exterior and retain lists $L$. With
$r(v)=|N_R(v)|$ the bounds are
\[
 \begin{array}{c|ccc}
              & T & R & v\in B\\\hline
 |L|\text{ at least}&5&4&2+r(v)
 \end{array}
\]
The four positive numbers $r(v)$ sum to eight and are at most four.
Two are at least two. Thus we may prescribe any listed color at
any one vertex of $B$ and finish $B$ greedily, saving a different
vertex with four choices for last.

After coloring $B$, each representative has a set of at least
two remaining colors. Choose three distinct colors on $T$
without containing any of these four sets. Only pairs and triples
matter.
\begin{itemize}
\item If a color on the first list lies outside all forbidden
pairs, take it. There are at least $4\cdot3$ ordered completions,
and each forbidden set excludes at most two.
\item If at most three distinct pairs cover that list, there must
be three. With at most one triple there are at most nine incidences.
Since five colors each occur in a pair,
some first-list color occurs only once, in a pair. Take it and
avoid its mate. Of at least $3\cdot2$ completions the other pairs
exclude at most four.
\end{itemize}

So failure always leaves four distinct pairs. Every representative
starts with exactly four colors and loses both neighbor colors.
Prescribing at $v\in B$ shows that its list is contained in every
adjacent representative's list. Thus $r(v)\le2$ everywhere,
so all equal two and lists agree across every incidence.
Two representatives sharing a neighbor have different neighbor
pairs, else their remaining pairs agree. These pairs cover three
body vertices, so every other pair meets one of them. All four
representatives have the same four-list. A color outside it on
the first triangle list gives the first case. This contradiction
proves $m=0$.
\end{proof}

\section{A simultaneous choice of neighbors}\label{sec:board}
For the choice of neighbors compare Wang~\cite[\S8]{Wang}.
We shall choose one position for all witnesses at once.
By Proposition~\ref{noore} we may begin at a position with no
Ore witness. Follow ordinary moves to a sink. Throughout that sink
there are no Ore witnesses, by the backward argument of
Section~\ref{sec:minimum}. The remaining task is to find a position
at which every witness has too few places to allow a return.

\subsection{A common fixed set}
At a position omit from the fixed set each vertex $z$ that is the
unique contact of a fixed $v$ in some counted component of $X-v$.
Write $F$ for what remains. Every fixed vertex of a witness belongs
to $F$, and with it every neighbor in $F$ belongs to that witness,
by the fixed-vertex observation of Section~\ref{sec:ore}.

In fact $F$ is constant. An attachment as above after a move
$x\to w$ contains no release by the two-contact observation of
Section~\ref{sec:walk}. In particular the component avoids $w$.
If new, it must have touched $x$, so meets the departing witness
minus $x,v$. This remainder is connected, since $v$ if present
is low. The component would therefore contain the stationary
release mate, impossible. Thus attachments only disappear.
Return in the sink gives equality.

\subsection{Rows of spare places}
In any witness call a high \emph{surviving} if it is no endpoint
of an original detachable four. Consider a component of $g\ge2$
surviving highs. Their entire release group $P$ lies in the
witness. Write $p=|P|$, $D$ for the support carrier and $s=|D|$.
Then
\begin{equation}\label{out}
 2\le g\le p\le s-4\le4,\qquad e_G(P,X\minus W)\le p-g<p-1 .
\end{equation}
Indeed each group member uses at least four of its five edges
and each high uses all five.

If there is a blocked member, reserve the pair and designate one
blocked end. By Lemma~\ref{block} it has a triangle of fixed
neighbors. Otherwise the whole group has a domain with $p-1$
spares opposite by Section~\ref{sec:selection}. Call a carrier
with such a whole group and pool \emph{available}, whether or not
a witness uses it. Take $p\ge2$ throughout.

Start anywhere in the sink. Choose one domain for each available
carrier, giving its $p-1$ spares permanent places. These domains
and places form our \emph{board}. Allow ordinary moves exchanging
a high with a spare in its domain. The high takes the spare's place.

Domains of distinct carriers are disjoint. Here they belong to
different release groups, and opposite they lie in disjoint
supports by rigidity. Each group has constant size. Indeed its
carrier has four opposite occupants and a constant set of fixed
vertices here. The remaining vertices here are precisely the group,
since each release in the carrier completes the opposite four.
Thus each chosen domain still contains the whole group after a move.

No new carrier can become available on the board. Its domain
would be disjoint from every chosen domain, so none of its vertices
has changed sides. Follow ordinary moves back to the start in the
sink. This walk need not stay on the board. The domain persists by
Section~\ref{sec:selection} and Lemma~\ref{persist}. At the start
its members are on the same sides as now, and the group has the
same size. Hence it was already available.

A neighbor in $F$ outside $D$ \emph{qualifies} for a row if at
most $p$ of its $2p-1$ domain members see it. Each surviving high
in the row has at least two qualifying neighbors. Indeed any two
outside vertices failing the numerical test see at least
$2(p+1)-(2p-1)=3$ common domain members. These three vertices form a triangle in $U(D)$, so
$s+2\le8$ by G2. For $p\ge3$ this is impossible, and even one
failure requires $s+1\le8$. For $p=2$ every failure sees the
same triangle. Thus at most $8-s$ fail, while at least $10-s$
side neighbors are outside $D$, all fixed in the witness by
separation.

If a spare sees a qualifying $z$, some member here misses $z$,
since otherwise $p+1$ domain members see it.
Its trial against that spare excludes $z$ from \emph{every}
witness by Lemma~\ref{trial}. The same holds for each neighbor
of $z$ in $F$ by closure. We need only the existence of this
trial. No change of position is made here.

\subsection{Growing the paths}
An arrow $a\to b$ records an edge $uw$ from a current member
$u$ of the row of $b$ to $w\in F$. The spare in $a$ must see a
qualifying vertex $z$ for its own row with $z=w$ or $zw$ an edge.
Call a diagram possible if some board position realizes all its
arrows with distinct recorded edges. Erasing arrows preserves
possibility. When adding arrows we may change the position and records.

Draw loops at unused places as long as possible. Then take any
unused place and grow a directed path backwards, prepending one
unused place at a time until no further extension is possible.
Repeat until every place is used. A path may have just one place.
Fix a position realizing the final diagram.

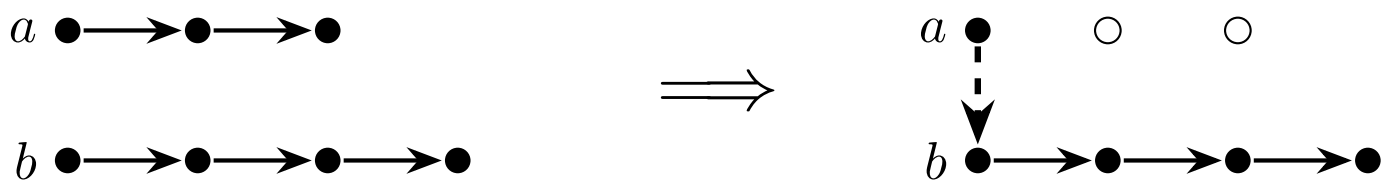
\begin{figure}[ht]
\centering
\begin{tikzpicture}[>=Stealth,scale=.86,every node/.style={font=\small}]
\foreach \k in {0,7}{
\foreach \x in {0,1,2,3}{\fill (\k+\x,0) circle(2.8pt);}
\foreach \x in {0,1,2}{\draw[->,thick,shorten >=3pt,shorten <=3pt] (\k+\x,0)--++(1,0);}
\node[left] at (\k-.08,1) {$a$}; \node[left] at (\k-.08,0) {$b$};}
\foreach \x in {0,1,2}{\fill (\x,1) circle(2.8pt);}
\foreach \x in {0,1}{\draw[->,thick,shorten >=3pt,shorten <=3pt] (\x,1)--++(1,0);}
\fill (7,1) circle(2.8pt);
\foreach \x in {8,9}{\draw (\x,1) circle(2.8pt);}
\draw[->,very thick,dashed,shorten >=3pt,shorten <=3pt] (7,1)--(7,0);
\node at (5,.5) {\Large $\Longrightarrow$};
\end{tikzpicture}
\caption{The path starting at $b$ was built first. The exchange
at $a$ would give the dashed extension even after we forget the
later path.}\label{fig:paths}
\end{figure}

\begin{lemma}\label{paths}
In any witness at this position, distinct surviving highs in
nonreserved components of size at least two cannot have qualifying
neighbors that coincide or are adjacent.
\end{lemma}
\begin{proof}
Every recorded edge leaves the witness at its fixed end whenever
its group participates. Thus by \eqref{out} each participating row
has a place without an incoming arrow. For two offending highs
$x,u$ with neighbors $z,w$, choose such starts $a,b$, the same
one for the same row. If distinct, let the path starting at $b$
be the earlier one.

Exchange $x$ for the spare at $a$. Erase any arrow out of $a$
and draw $a\to b$ recording $uw$. The new spare $x$ sees $z$,
still qualifying. Every retained arrow keeps its spare, and its
recorded group member could not have left since $x$ used all its
edges in the witness. The new edge is fresh for the same reason
at $u$.

If $a=b$, the new loop is possible together with all the original
loops, contrary to our stopping rule. Otherwise discard the paths
built after the one starting at $b$, retaining the new arrow
$a\to b$ as in Figure~\ref{fig:paths}. When we stopped growing that path,
$a$ was unused. We could have prepended it.
\end{proof}

\section{Counting the vertices of degree four}\label{sec:census}
Suppose a witness $J$ remains at this position. For every high in
Lemma~\ref{paths} choose two qualifying neighbors. Call such
a high \emph{live}. Choices from different highs are distinct
and nonadjacent.

\subsection{Suppression of detachable fours}\label{sec:suppress}
Compare Wang~\cite[Lemmas 6.1 and 6.2]{Wang} for the fork
and the reduction at a four.
Suppress each original detachable four by deleting its interior
and adding the edge between its two ends. By Lemma~\ref{pair}
this leaves a critical graph, and an Ore result would lift to an Ore original,
since the split child has order five and is critical, hence complete. Each end becomes low. Distinct interiors are
disjoint since a low there sees exactly its three low mates and
one high. Another original four retains all its edges. Its
complement beyond the pair is nonempty by minimum degree at the
ends, which have just two contacts to the four. Thus the pair
still separates, in the same orientation by the two contacts.
In particular it cannot use an end already lowered. This proves
inductively that all the suppressions are possible. Ignore any new
four exposed in the process.

In the resulting $J_0$ the highs are precisely the survivors,
with unchanged neighborhoods. All chosen vertices and all
designated triangles survive, since only endpoints see a removed
interior. They are fixed lows of $J_0$.

\begin{lemma}\label{fork}
Some high of $J_0$ has two high neighbors.
\end{lemma}
\begin{proof}
Otherwise the highs induce just a matching with isolates.
For $\ell$ lows and $h$ highs, \eqref{density} gives
$\ell-h\le2$, so the lows span at most $(4\ell-4h)/2\le4$
edges. They cannot be bipartite, else use two colors on each
part of the high--low division. Thus they contain a triangle
$T$ (a shortest odd cycle has length at most four, and absence
of odd cycles permits coloring by distance parity).

In every $4$-coloring off $T$, the two exterior contacts at
each member have distinct colors and the same color pair occurs
at all three members, by Hall. Color highs with $0,1$ and the
remaining lows with $2,3$. At most one low edge remains.
A low contact would require one at each member, impossible.
The two high contacts at each member are matched, since otherwise
we can flip a component. No high sees all of $T$, else its mate
does too, forming a five in a critical graph with a high.

Recolor a high meeting $T$ with $3$. This contradicts equality
of the color pairs. The only obstruction is that the remaining
low edge exists and the high sees both ends, since otherwise we
can put $3$ just on a missed end and $2$ on all other remaining
lows. So every high meeting $T$ sees both ends of that edge.
There are at least two distinct matched pairs, giving either
low end five neighbors.
\end{proof}

\begin{lemma}\label{covered}
Every low vertex of $J_0$ is either a chosen neighbor of a live
high or a vertex of a designated triangle.
\end{lemma}
\begin{proof}
Write $H$ for the number of live highs, $b$ for the number of
reserved pairs and $n$ for the isolated highs of $J_0$. Since
the highs induce disjoint cliques, Lemma~\ref{fork} gives $H\ge3$.
By \eqref{density},
\[
                       \ell\le H+2b+n+2.
\]
Count the two choices per live high and the three triangle vertices
per designated end. Two designated triangles meeting at a low
coincide, since that low has only two places left besides their
owners. Such a triangle occurs twice and admits no choice. A
single triangle admits choices from at most one high, hence at
most two. Thus with $d,q$ lows counted twice and zero times,
respectively,
\[
                 \ell=2H+3b-d+q,\qquad d\le2b.
\]

Let $I$ consist of the $n$ isolates and the nondesignated ends
of the $b$ pairs. Add one high in a three-vertex high component
with both choices off the triangles if possible. Put $t=1$ if
we did and zero otherwise. This is an independent set and nonempty,
since otherwise $2H\le\ell\le H+2$. No doubly counted low sees
$I$. Both contacts outside its triangle go to designated ends
or a high choosing on that triangle. Lemma~\ref{inc} applied to
$I$ and its low neighbors gives
\[
              5n+4b+3t<2(n+b+t)+\ell-d.
\]
The exact count and $d\le2b$ give $2H+b+q\le\ell$.
Adding $3n+2b+t<\ell-d$ to the exact count in the form
$2H+3b+q=\ell+d$ gives
$2H+5b+3n+q+t<2\ell$. Use $\ell\le H+2b+n+2$ in both.
Using integrality gives
\[
 H+q\le n+b+2,\qquad n+b+q+t\le3,\qquad H+2q+t\le5.
\]
If $q>0$, then $H=3$, $b\le2$ and $t=0$. But the three live
highs form a triple and at most two of them can choose on a
designated triangle, giving $t=1$. Therefore $q=0$.
\end{proof}

\begin{proposition}\label{onepart}
Given a selected partition $(X,Y)$, there is a sequence of trials
on $X$ ending in a partition whose first part is $4$-colorable.
\end{proposition}
\begin{proof}
Go to the position of Lemma~\ref{paths}. If there is a witness
$J$, apply Lemma~\ref{covered} to the graph $J_0$ obtained from it.
Every low of $J_0$ is therefore fixed. A suppression would leave a former
high among these lows, so there were none. Hence $J=J_0$, every
low is fixed, and $J$ is induced.

Exchange any live high $x$ for a spare. There is a stationary mate since $p\ge2$.
Apply Lemma~\ref{return} to all $p$ domain members now here.
They form a clique containing this mate. Each chosen neighbor of
$x$ sees $x$ and at most $p-1$ of those members. At return one
of them therefore misses that neighbor and can try $x$.
Lemma~\ref{trial} excludes both chosen neighbors from $K$.
But now \eqref{cut} and \eqref{returncut} give
\[
              4\le e_K(S,V(K)\minus S)\le 5-2=3,
\]
a contradiction.
\end{proof}

\begin{proof}[Proof of Theorem~\ref{main} for $k=9$]
Choose a selected partition. By Proposition~\ref{onepart} we can
make $X$ $4$-colorable. Starting at the resulting partition, apply
the same proposition to $Y$. Every exchange in this second
sequence preserves $4$-colorability of $X$ by the homomorphism
in Section~\ref{sec:critical}. Coloring the two parts from disjoint
palettes gives an $8$-coloring of $G$, a contradiction.
\end{proof}

\section{Reduction to maximum degree nine}\label{sec:finish}
We give the special case of Rabern's independent set
lemma~\cite{RabernHit} needed for the reduction of Kostochka~\cite{Kostochka}
and Catlin~\cite{Catlin}. See Rabern~\cite[Lemma 4.2.2]{Thesis}
and Cranston and Rabern~\cite[Lemmas 1.6 and 1.9]{CR}. The counting
argument follows Wang~\cite[\S2.1]{Wang}. In our first
proof~\cite{first} we obtained the required independent
transversal by three successive halvings.

\begin{lemma}\label{hit}
Let $m\ge9$ and let $G$ be a graph with $\Delta(G)\le m+1$
and $\omega(G)\le m$. Some independent set in $G$ meets every
$K_m$ in $G$.
\end{lemma}
\begin{proof}
In $G$ choose a maximal family of pairwise disjoint $m$-cliques.
Every $m$-clique meets a chosen one. For each chosen $D$ let $Z$
consist of the vertices outside it in $m$-cliques meeting $D$.
A meeting clique misses at most two vertices of $D$ by the degree
bound at a common vertex. Hence each vertex of $Z$ misses at
most two in $D$. Three such vertices would have a common neighbor
in $D$, impossible. So $|Z|\le2$. Also $Z$ avoids every other
chosen clique, since its vertices already see at least $m-2$
members of $D$.

Take as core of $D$ the members seeing all of $Z$. Each lies
in every $m$-clique meeting $D$, else it could be added to that
clique. If $|Z|=1$ the only outsider misses at most one member
of $D$, since the meeting clique uses no other outsider. Thus
the core either has at least $m-1\ge8$ members, or $|Z|=2$ and
it has at least $m-4$ members, each with all its neighbors in
$D\cup Z$. In the latter case any core member will do.

For any collection of the big cores, adding a further big core
multiplies the number of independent choices of one vertex per
core by at least four. Induct on the collection size, starting
with one empty choice. If there are $N$ old choices, an edge to
an old core forbids at most $N/4$ extensions by induction with
that core removed. Each new candidate sees at most two vertices
outside its clique. Thus there are at least
$8(1-2/4)N=4N$ choices. Taking one representative from each core in this way
gives the desired independent set.
\end{proof}

\begin{proof}[Proof of Theorem~\ref{main}]
We have proved the case $k=9$. Let $k\ge10$ and suppose the theorem
holds for $k-1$. By Lemma~\ref{hit} with $m=k-1$ there is an
independent set $I$ meeting every $(k-1)$-clique. Extend $I$ to
a maximal independent set. Then $\Delta(G-I)\le k-1$ and
$\omega(G-I)\le k-2$. By induction $G-I$ is $(k-2)$-colorable.
Use the last color on $I$.
\end{proof}

\section{Concluding remarks}\label{sec:remarks}
How much of the argument can be read from a single critical graph?
For a $5$-critical graph $J$ with $\Delta(J)\le5$, put
\[
                 H=J[\{v\in V(J):d_J(v)=5\}].
\]
Recall that we call a graph \emph{Ore} if it can be built from
copies of $K_5$ by Ore compositions.

\begin{conjecture}\label{conj:high}
Suppose every component of $H$ is a clique. If, for each
$4$-clique $C$ of $H$, every vertex of $J$ outside $C$ has at
most one neighbor in $C$, then $J$ is Ore.
\end{conjecture}

To see why this would help, take any witness $J$ in a selected
partition. By Lemmas~\ref{saturated} and~\ref{sep}, adjacent highs
have the same support. Highs with the same support are adjacent
in $G$, and the edge belongs to $J$ since a high uses every edge
on its side. Thus the components of $H$ are cliques. Moreover,
a four $C$ of highs together with its common support forms an
eight in $G$. By G2 every other vertex of $J$ sees at most one
member of $C$. The conjecture would therefore make every witness
Ore. Proposition~\ref{noore} would then give Proposition~\ref{onepart}
directly, dispensing with the simultaneous choices and the count
in Sections~\ref{sec:board} and~\ref{sec:census}.

The condition on fours is necessary. Replace the vertices of a
$5$-cycle in cyclic order by cliques $\{v\},A,B,C,D$ of orders
$1,2,2,2,2$, joining consecutive cliques completely. The resulting
graph has independence number two, so its nine vertices require
at least five colors. Its highs form the four $B\cup C$, and each
vertex of $A$ sees both members of $B$. With twenty edges its
potential is $9\cdot9-4\cdot20=1$, so it is not Ore.

To check criticality, take a $5$-critical subgraph. It contains a
low since there are only four highs. It must use every edge
at that low. As the lows induce a connected graph and every high
sees a low, the subgraph is spanning and contains every edge
incident with a low. Deleting any edge of $B\cup C$ permits a
$4$-coloring. Give its ends color 1 and the other two vertices
colors 2 and 3. If the deleted edge runs between $B$ and $C$,
give $v$ color 1. Otherwise give $v$ color 2. In either case
each of $A,D$ has at least two colors left. Thus the critical
subgraph is the whole graph.

The proof of Lemma~\ref{fork} applies to any non-Ore $5$-critical
graph of maximum degree at most five. In particular the conjecture
holds if all components of $H$ have order at most two
(see also~\cite[Lemma 6.1]{Wang}). This suggests the next case.

\begin{question}\label{question:triangles}
Let $J$ be a $5$-critical graph with $\Delta(J)\le5$. If its
vertices of degree five induce a disjoint union of triangles,
edges and isolated vertices, must $J$ be Ore?
\end{question}

\appendix
\section{Local coloring tests}\label{sec:local}
Let $G$ again be a least counterexample for $k=9$. These tests give
G1--G5 of Section~\ref{sec:critical}. The arguments are adapted from Parts
I--III of~\cite{A353}.

The operation of deleting a clique and adding an edge between
outside neighbors occurs in Rabern's proofs of Brooks' theorem
\cite{Short,Brooks} and in Cranston and Rabern~\cite{Survey}.
We also use identifications. For the method of coloring joins from
lists of size degree minus one see~\cite[Chapter 5]{Thesis},
\cite[\S3]{CR} and~\cite{Beyond}.
\subsection{Neighbors of a clique}
We call vertices rows when discussing their lists, and call an edge to a
specified set a contact.

Given any proper induced subgraph colored from eight colors, each uncolored
vertex has its list of colors not seen there. With $d$ uncolored neighbors it
has at least \(d-1\) choices. We frequently use Hall's rule to finish cliques.

\smallskip\noindent\emph{One missing member.}
Suppose $u,v$ outside an $m$-clique $Q$ each miss just one
member, say $a,b$ respectively, with $a\ne b$. Assume $m\ge5$,
or $m=4$ and $uv$ is an edge. Color off $Q+u+v$.
We have two nonadjacent pairs $\{a,u\},\{b,v\}$. Within each pair
one list has size at least $m-1$ and the other at least three.
The remaining $m-2$ lists have size at least $m$.

Whenever possible color a pair alike and delete that color from
the other lists. When this stops after $r$ steps, $0\le r\le2$, there are
$m+2-2r$ uncolored vertices. A deficient family cannot contain
both members of a remaining pair, since their lists are disjoint
and their sizes sum to at least $m+2-2r$. Hence it has at most
$m-r$ members. It can contain no list from $Q-\{a,b\}$, since
these still have size at least $m-r$. But this leaves at most
$2-r$ lists, each of size at least $3-r$. Hall finishes the coloring,
a contradiction.

\smallskip\noindent\emph{At least two missing members.} A vertex $z$ missing at
least two members of a clique $K$ of order $m$ sees at most three there. Suppose
it sees a set $T$ of \(t\ge4\). Set \(B=K-T\). Color \(G-z\) and retain the
lists against the exterior of \(K+z\). On $T$,$B$,$z$ the lower bounds are
\(m-1,m-2,t-1\) respectively. Every available color of $z$ is used on $T$ in
every coloring of $K$ from those lists.

No \(b\in B\) can have a color $c$ available at $z$. Otherwise give $c$ to both.
Failure on \(K-b\) requires its list union after removing $c$ to have size
\(m-2\), since any \(m-2\) members include one of $T$. Thus all $T$ lists were
the same set $W$ of size \(m-1\), and the other \(B-b\) lists were contained in
$W$. The original color of $b$ was outside $W$. Every $z$ option is in $W$ and
any other member of $B$ misses at most one color of $W$. Exchange that member
with the $T$ owner of an available $z$ option. The $T$ row can take its color in
$W$ and $z$ is freed.

Now fix the $m$ colors used on $K$. A $T$ row carrying a $z$ option cannot have
a choice outside them. At most one $B$ row has such a choice, since otherwise
one of these rows could switch and free its old color for the $T$ row, which
misses at most one of the $m$ colors. The remaining $B$ row has at least \(m-2\)
choices among the $m$, disjoint from all \(t-1\) or more $z$ options. This
forces \(t\le3\).

\smallskip\noindent\emph{Independent tips.} Let $F$ be a clique of order
\(k\ge4\) and $b$,$c$ nonadjacent completions. In any coloring off these \(k+2\)
vertices the exterior contact colors on each member of $F$ are the same \(8-k\)
distinct colors. Indeed each $F$ list has size at least $k$ and each tip list
size at least \(k-1\). Unless the $F$ lists are identical of size $k$, Hall
permits avoiding any one color on $F$. The tip lists must therefore be disjoint, else avoid a shared color.
Every feasible palette on $F$ must contain one entire tip list, and each of the
two possibilities occurs by avoiding one color of the other list. Between two
feasible palettes one can move by single color changes of the palette, switching
alternating paths in the symmetric difference of the matchings. Indeed an alternating cycle leaves the palette
unchanged and a path exchanges just its two end colors.
Two consecutive palettes cannot cover both lists since \(2k-2>k+1\). This proves the assertion.
In particular any vertex seeing part but not all of $F$ has at most two contacts
in the display, since otherwise it could change its color alone in the exterior,
violating palette equality.

\subsection{Nine with a missing edge}
The first exclusion, for $K_6$ joined to three independent
vertices, is a case of Cranston and Rabern~\cite[Lemma 3.3]{CR}.
The analogous join with $K_5$ is exceptional there.

No $6$-clique is complete to three independent vertices. Indeed in any
$8$-coloring off these nine rows, the lists at the six have size at least seven
and at the three tips at least five. Two tips can take a common color. With any
color on the third, failure by Hall forces two distinct chosen colors and
identical seven-lists $W$ on the six, containing both. Every tip list is
contained in $W$, since otherwise two remaining tips can still share a color,
giving at most one forbidden color inside $W$. But three subsets of size at
least five in a seven-set have a common member. This is impossible.

Suppose a seven $F$ has two nonadjacent completions. Each row has one further
contact by the independent-tip lemma, with all these contacts monochromatic in
every exterior coloring. No such contact can see all $F$, since together with
the two completions this would give a nine or the previous obstruction. Thus
there are at least two distinct contacts. Any two must have a common seven in
the exterior. Otherwise add their edge there, permitted by the incidence bound
and creating no nine, and color the smaller graph. Hence each contact has
exterior degree at least seven, so meets at most two rows of $F$. There are at
least four contacts. Fix one and choose three others. The three common sevens
with the fixed contact lie in its at most eight exterior neighbors, so share at
least five vertices. Any one shared vertex sees six in the first seven and all
four contacts, impossible since the contacts are independent.

Consequently any exterior vertex at an $8$-clique sees at most three by G1. In
any smaller induced graph we may add edges of \emph{two stars of at most two
edges each} with distinct centers without creating a nine, subject to checking
degrees separately. Indeed if a nine occurs, removing all centers in it and
enough other vertices to remove two in total leaves an original seven. Each
removed vertex sees at least five of it originally, since missing edges from it
to the seven were added only at its own star. Thus it sees at least six by G1.
All seven would give an original eight seen at least six times. At six each they
miss the same member by G1. This gives a six with three completions, which are
independent (an edge would give an eight with an exterior row seeing six). This
contradicts the first paragraph.

\subsection{One contact}
Compare Cranston and Rabern~\cite[Lemma 2.10 and Corollary 2.11]{CR}
and Rabern~\cite[Lemma 3]{Notes} for the minimum-order version.

Let $Q$ be an eight and $z$ an exterior vertex seeing \(C\subset Q\) of size at
least two, with $C$ its exact contacts there. Take \(v\in Q-C\). Off $Q$ add the
star from $z$ to the at most two exterior contacts of $v$. Color this smaller
graph and put $z$'s color on $v$. Greedily finish \(Q-C\) since at least two
rows are still blank. Each row of $C$ has at most one exterior contact besides
$z$. Failure on $C$ by Hall forces every row to have such a contact, and all of
them to have the same color different from $z$'s. There cannot be two distinct
such contacts. Otherwise add their edge as well as the star and repeat. Even if
one or both are star leaves, the added degree is paid by different deleted
neighbors. Thus one vertex $w$ is the extra contact at all of $C$. Applying the
result to $w$ shows its $Q$ contacts are exactly $C$ since its common extra contact must be $z$ on $C$,
hence everywhere that $w$ meets $Q$.

Choose distinct \(v_1,v_2\in Q-C\). Off $Q$ add the two stars from $z$ and $w$
respectively to the exterior contacts of these two rows. All incidences are
paid, including a possible common leaf. Color, and put $z$'s color on \(v_1\),
and $w$'s on \(v_2\) if different. Greedily finish \(Q-C\). Both exterior colors
at $C$ are used there, so $C$ finishes. This proves one-contact.

\subsection{An elementary list test}

Suppose a noncomplete $n$-vertex graph $D$ has lists of size at least
\(d_D(v)+2\) from an \((n+2)\)-set. If no nonadjacent pair has intersecting
lists, each maximal independent set $I$ satisfies
\[
    n+2\ \ge\ \sum_{v\in I}|L(v)|\ \ge\ \sum_{v\in I}(d_D(v)+2)
    \ \ge\ n+|I|,
\]
by domination. Extend any nonedge to such a set. Equality implies its two
endpoints have no common neighbor and neither has a surplus over degree plus
two. It follows $D$ consists of two disjoint cliques, and every list is at its
lower bound. With a palette of size only \(n+1\), a repeat on a nonedge is
always possible.

\subsection{Triangle bound}
This is the exclusion underlying the equivalent form of the
conjecture in Cranston and Rabern~\cite[Lemma 2.16 and Corollary 2.17]{CR},
also~\cite[Lemma 7.2.17]{Thesis}. Six common neighbors suffice
for the forbidden join as a subgraph, whatever edges they span.

Suppose a triangle $T$ has a set $B$ of all its common neighbors of size six or
seven, the only possibilities above five. $B$ contains no five by one-contact at
the eight with $T$. Against the exterior of \(T+B\) each $B$ row has at least
\(d_B+2\) choices. Any partial proper coloring there can finish $B$ greedily
since $T$ is blank.

At six, if every $T$ row has an exterior contact, enforce different colors on
two distinct such contacts by adding their edge. There are two distinct ones
since otherwise $B$ would have size seven. Thus whenever $B$ uses at most five colors, each triangle
list has size at least two, with either a third color on one list
or two different lists. Hall finishes $T$. It suffices to repeat a color on two nonadjacent
$B$ rows. If no repeat is possible in the present lists, the list test gives two
clique components, each of size at least two since there is no five. Delete
\(T+B\), keep the possible added edge and prescribe equality on one pair across
the cliques by one new vertex joined to the union of its two rows' exterior
contacts. This costs at most \(12-4=8\), at most five per row. No nine through
the prescription is possible since even removing one endpoint of the added edge
leaves an old seven to cover, where each row sees at most three by G1. All old
degrees are paid by distinct deleted incidences. This gives the desired repeat.

At seven it suffices to save two colors on $B$. By the list test some pair
$u$,$v$ can repeat a color in an exterior coloring. For \emph{any} such
repetition consider the other five rows $D$, removing the repeated color from
their lists. Each retains at least \(d_D+2\) colors, and at least \(d_D+3\) if
it sees both $u$ and $v$. Indeed a row seeing neither could not have had that
color, since a triple already suffices. The palette now has size seven. No second repeat is possible, since it too would let us
finish. The five rows do not form a clique, as $B$ contains no five. Thus $D$ is two cliques $X$,$Y$ by the list test, say
\(|X|\ge|Y|\), and no $D$ row sees both $u$ and $v$.

Every cross pair \(x\in X,y\in Y\) can itself repeat in some exterior coloring.
Prescribe as above at cost at most \(12-3=9\) since the degrees within $D$
already sum to three. Here no additional edge is needed, and the two rows cannot
cover an old eight by one-contact. Thus \textbf{every} deletion of such $x$,$y$
leaves two clique components, with no remaining vertex seeing both $x$,$y$.

If $Y$ is a singleton, deleting it and any $x$ leaves a triangle from $X$. One
of $u$,$v$ joins this triangle and the other is isolated since they are
nonadjacent. The joining row must be the same for every $x$ by overlap, giving a
five with $X$. If \(|Y|=2\), deleting $x$,$y$ leaves nonempty parts of both
cliques. The two nonadjacent rows $u$,$v$ must join different parts. The
assignment to $X$ is fixed by overlap as \(|X|=3\), and hence so is the
assignment to $Y$. Thus $B$ consists of complete components of sizes four and
three. Prescribe two disjoint cross pairs with adjacent new vertices, each at
cost at most \(3+4+1\). A nine would again require coverage of an old seven,
impossible. This supplies the two repetitions and finishes the proof.

\subsection{Equality prescriptions}

We will use equalities between nonadjacent rows to leave extra colors for a clique.

A useful small construction deletes vertices and prescribes equality of colors
on a nonadjacent pair of deleted vertices by adding one vertex adjacent to their
remaining neighbors. Each old incidence is paid by an edge to its own deleted
vertex. We use pairs with at most five remaining contacts per member and nine in
total, or eight in total when joining two such prescription vertices. A nine
using one or two prescription vertices would require covering an old seven,
impossible by G1. With just one prescription we can also add one edge or a
two-edge star among old vertices if the incidences are paid separately. Removing
the star center leaves the same seven to cover in a nine through the
prescription. A nine on old vertices alone violates one-contact on an original
eight. In all applications the smaller graph has fewer vertices and so admits
eight colors.

\subsection{Clique classes}

Two cliques of sizes six and six, or seven and five, cannot meet in exactly two
vertices. Their remaining wings total eight vertices. Across them there are two
disjoint nonedges, since otherwise removing a common endpoint would leave a
nine. Delete the union, prescribe these two pairs with joined vertices of costs
\(4+4+1\) or \(3+5+1\), then finish the wings greedily since both common
vertices are blank. The wings use at most six colors and the common pair
finishes. Intersections of size one violate the degree bound and size three the
triangle bound. Thus every five through a member of a seven lies in a seven,
using G1 at the fifth member for intersection four. Call members of sevens
large.

Intersecting sixes meet in at least four, so intersection is transitive. If they
meet in four, every remaining vertex sees one of the two across by G1. If these
edges were a matching, the two opposite vertices to one cross edge miss
different vertices of the six formed by that edge and the four, impossible. Thus
the union contains a seven. In a class of intersecting sixes, an eight excludes
further vertices by one-contact. In a class with a seven, every further six
meets the seven in at least five by testing all its six-subsets. Each further
vertex sees at least six of the seven, and there is at most one such vertex by
the triangle bound. In the absence of a seven all distinct sixes in a class have
the same common five by the one-missing-member test. Their remaining vertices
are independent, at most three by the triangle bound. In particular two
intersecting sevens have union an eight, an eight minus one edge, or a single
seven.

Return to a four $F$ with nonadjacent completions $b$,$c$ in the independent-tip
test. There is no second five on the edge $xb$ for \(x\in F\) with its other
three vertices $P$ outside the display. A $p$ in $P$ seeing the full core would
give a six \(F+b+p\), forcing $c$ to see $p$ as well by G1.
Now $b,c$ are independent tips on $F+p$. Both remaining $P$ members
see $x$,$p$,$b$, so must complete the enlarged core by the partial-contact
bound. The resulting eight has an outsider $c$ seeing five members, impossible.
Thus every $p$ sees just $x$,$b$ in the display. Delete the display and $P$,
prescribe equality on a $p$ and some \(t\in F-x\) at cost \(5+4\). Finish $P$
since $x$,$b$ are blank. The resulting coloring off $F+b+c$ uses the color of $p$
at an exterior neighbor of $x$ and at none of $t$, contradicting the exterior palette equality at $x$,$t$.

\subsection{Intersections of a five and a six}

At intersection three assume their vertices are nonlarge. Denote the common
triangle by $T$ and the remaining triangle and edge by $U$,$V$. These wings are
anticomplete. If a $V$ member sees $U$ at all, it sees at least five members of
the six. Seeing all six gives a seven. At five the other $V$ member sees $T$ and
the new tip, hence must complete the five-core by the partial-contact bound.
Again there is a seven.

Each $T$ member has two further contacts. We show that these six contacts are
distinct, that no edge joins different pairs, and that they all miss both wings.
Delete the display and prescribe one repeat on $U$,$V$ at cost \(4+5\). Finish
the wings with $T$ absent. Hall failure on $T$ now requires each $T$ member to
see exactly the same pair of exterior colors off the four colors on the wings.
Thus a single common contact between two pairs would allow adding an edge
between the two unmatched contacts. Two identical pairs against a disjoint third
would allow adding a star from a shared contact to the third pair. Three
identical pairs violate the triangle bound. Once disjoint, any edge between
pairs would allow adding a second edge from its endpoint to the other member of
the other pair. Finally if a $T$ contact sees a wing row, add the star from it
to another pair. Choose the prescription avoiding the wing row if there is only
one such incidence. Indeed the star center loses both a center and a
wing neighbor. If it loses two wing neighbors, one of those
incidences can even pay for adjacency to the prescription.
Each leaf loses its own center contact. The degree bounds hold in each test, and each test
contradicts the required equality.

At intersection two write $x$,$r$ for the common vertices and $U$,$V$ for the
wings of sizes three and four. They have a common additional neighbor $z$.
Indeed prescribe a cross nonedge as in the two-wing argument, imposing an edge
between the additional neighbors if both exist and are distinct. Finishing the
wings with $x$,$r$ absent uses at most six colors, forcing both additional
neighbors to exist and have the same color. Thus $x$,$r$ are true twins. The
wings are anticomplete. A cross edge $uv$ would give $u$ a nonneighbor $t$ on
$V$ and $v$ a nonneighbor $s$ on $U$ by the triangle bound. Prescribe $ut$ and
$sv$ with joined vertices, each costing at most eight old contacts due to $uv$.
Two repetitions suffice even with $z$ present.

Finally $z$ sees at most one wing vertex. Match $U$ into $V$ using a pair both
missing $z$. This is possible since completing $U$ would give two sixes meeting
in two and completing $V$ would give a seven meeting the five in two. Replace
the display by three mutually nonadjacent prescription vertices for the matched
pairs. In a coloring of this smaller graph all three take one color $e$, or two
repetitions suffice. Here two disjoint repetitions with distinct colors save two
colors, as does a triple. If two prescribed pairs receive distinct
colors, transfer just those pairs and finish greedily.
Any color common to the available lists of any two opposite
wing rows against the exterior can only be $e$, since at most two of the three matched pairs
meet these rows and a disjoint pair can still use $e$. The color at $z$ is unavailable on every wing row since if
used there, one disjoint repeat already suffices. No color available at $z$
against the rest of the exterior equals $e$, since otherwise use it on
$z$ and the matched pair missing $z$. This saves two colors among
the eight common neighbors, which can be finished with the twins blank. So $z$ can range over its available colors keeping
all prescriptions. Each of these colors must occur on the unchanged contacts of
both members of the pair missing $z$. Indeed the two available wing lists have intersection at
most one, so their complementary forbidden sets together
cover at least seven colors. There are at most nine incidences,
permitting at most two common colors. Thus $z$ has
at least six exterior neighbors and at most one wing neighbor.

\section{The potential of a critical graph}\label{sec:density}
Here is the $5$-color case of the potential argument of Kostochka
and Yancey~\cite{KY}. Degrees in this appendix need not be bounded by five.
Call degree four low and every larger degree high.
For related counts between high and low vertices in list-critical
graphs see Kierstead and Rabern~\cite{KRbound} and Cranston and
Rabern~\cite{CRbound}. We need the sharper ordinary critical
bound distinguishing the Ore graphs.

\begin{lemma}[Incidences]\label{inc}
In a critical graph let $A$ consist of lows and $B$ of vertices of
degree five. If one part is independent and their union is nonempty,
then $e(A,B)<|A|+2|B|$.
\end{lemma}
\begin{proof}
We use the kernel argument of Kostochka and Yancey,
as in Kierstead and Rabern~\cite[Lemma 2.1]{KRkernel}.
Compare also Wang~\cite[Lemma 8.1]{Wang}.
Take a violation minimal under deletion of vertices. Give each $a$
one incident crossing edge and each $b$ two, all distinct. Hall's
rule applies to these requests since removing any subset of vertices
loses at least the number of edges requested by that subset.
Direct each assigned edge towards its owner and all remaining
edges on $A\cup B$ both ways.

Every induced subdigraph has a kernel, an independent set reached
by an arc from each vertex outside it. Try the independent part.
If it fails, include a vertex of the other part with no arc towards
it. All its neighbors point to it, so delete its closed neighborhood
and recurse. Color the exterior. Writing $d$ for the degree inside $A\cup B$, a low
has at least $d$ choices and at most $d-1$ outneighbors.
A degree-five vertex has at least $d-1$ choices and at most $d-2$
outneighbors. Pick a color, give it to
a kernel among those listing it, and erase it. Every remaining
vertex losing a color loses an outgoing arc. Iteration colors
the graph, a contradiction.
\end{proof}

\subsection{Contracting a coloring}
Take a smallest critical non-Ore counterexample $H$ to
\eqref{density}, breaking ties by fewest edges. Thus $\rho(H)\ge3$.
By Lemma~\ref{pair} there is no separating pair, since either non-Ore child would give
$\rho(H)\le 2+5-5=2$, and two Ore children give an Ore graph. We have at least six vertices.
Write $\rho(R)$ for the potential of an induced subgraph. Its
\emph{border} consists of vertices seeing the exterior.

Color a proper set $R$ of at least five vertices. Contract each
color class, making the representatives a clique and suppressing
parallel edges. The result is smaller and still fails. Take a
critical subgraph $J$ using $t$ representatives and outside set $D$.
Both parts are nonempty. Counting edges gives
\[
 \rho(R\cup D)=\rho(R)+\rho(J)-\rho(K_t)-4\lambda .
\]
Here $\lambda\ge0$ counts surplus edges on $D$ and from $D$ to $R$
over those used by $J$, together with missing clique edges among
its representatives. By induction $\rho(J)\le5$. The four prices
$\rho(K_t)$ are $9,14,15,12$. Thus enlarging $R$ costs at least
four units of potential. Iteration gives $\rho(R)\ge7$. At
$\rho(R)\le9$ the first enlargement finishes, $t=1$ and
$\lambda=0$. In particular
every coloring makes the border monochromatic. Indeed all edges
to the exterior must be accounted for at the single representative.

\subsection{Separating two vertices}
In fact every two distinct vertices of any proper subset can be
colored differently there. Otherwise take a smallest subset $R$ forcing some pair $u=v$ in color. Then $R+uv$ contains a spanning critical
subgraph, by minimality. Hence $|R|\ge5$ and $\rho(R)\le9$.
The lower bound seven forces every edge to be used, so $R+uv$
is Ore and $\rho(R)=9$.

We give the short reason why an edge-deleted Ore graph with this
minimality cannot force \emph{three} vertices alike. Induct on
the construction. For a five the assertion is immediate. In a
composition with ends $a,b$, the removed edge $uv$ must be on the
edge side, else that side alone forces $a=b$. Restore $ab$ there.
This smaller edge-deleted graph inherits separation on every proper
subset. For a test containing both ends adjoin the split side,
which enforces $a\ne b$ and allows any ordered distinct colors.
For any other test nothing has changed. Hence a third vertex on the
edge side can be distinguished from $u$ by induction and gluing.
For a third vertex on the split side first color the restored edge
side minus $uv$. If $u$ has an end color, distinguish the third
vertex from that end on the split side by proper-subset separation.
Otherwise permute the two unused end colors on that side.
This proves the assertion. But $R$ has at least three border vertices,
since one or two would separate. They are forced alike.
Choose two of them as the forced pair instead of $u,v$.
Minimality still applies, so adding the edge between these two
again gives an Ore graph. The third contradicts the assertion. Now any proper set of
order at least five and potential at most nine would force its
border monochromatic by contraction. Thus
\[
             \rho(R)\ge10\qquad(5\le |R|<|H|).
\]
An outsider sees at most two of a four, since three contacts
would give a proper five-vertex set of potential at most nine.
Two lows of a four must have the same extra neighbor. Otherwise
delete just those two and color their extra neighbors differently.
The two deleted vertices each have at least one color and cannot
both be forced to the same one. Thus every four contains at most
two lows.

\subsection{Sets of small potential}
We use two simple observations about an Ore graph in which all
sets of at least five vertices disjoint from a prescribed set have
potential at least ten.
\begin{itemize}
\item Off a prescribed vertex there is a four of lows. In a
composition the edge side including the ends has potential nine,
so contains that vertex. Recurse in the split child off its split
vertex. The base case is a five.
\item Off a prescribed clique in a nontrivial composition there
is a four with at most one high. If the clique lies on the edge
side use the preceding argument in the split child. Otherwise it
lies on the split side and uses at most one end. In the edge child
avoid that end (either if neither is used). Only the other end can change degree.
In both recursions a set avoiding the indicated vertex
induces exactly the same edges as in the parent and avoids
the original prescribed set.
\end{itemize}

Suppose $\rho(R)\le12$, $|R|\ge5$ and at least two vertices lie
outside. Separate two border vertices and contract as before.
The enlargement finishes since its potential is at most eight.
For $t=1$ we lose a link, so $\lambda\ge1$. In all cases
$\rho(K_t)+4\lambda\ge12$, whence $\rho(J)\ge3$ and $J$ is Ore.
The avoidance observations apply because every set
avoiding the representatives is a proper subset of $H$, with
at most the edges it has in $H$. At $t=1$ we lose at most one edge. Avoiding that representative
gives a four with at most one high in $H$, impossible. Otherwise
there is no loss and the representatives form a clique. The
second observation forces $J=K_5$. Now $t=3$ costs too much
and $t=4$ leaves only one vertex outside. Thus the exterior is a
triangle of lows.

In particular every such proper $R$ contains all highs, also for a singleton exterior $v$ since
$3\le\rho(H)=\rho(R)+9-4d_H(v)$ implies $d_H(v)\le4$. At most two members of
any four in $R$ lie on the border. For a singleton exterior this
was proved above. For the triangle, each vertex has two contacts
in $R$ and hence at least two colors left. Failure requires three
identical two-element lists, so the contacts use only two colors.

\subsection{Twins and cloning}
Suppose adjacent lows $x,y$ have the same three other neighbors.
There is at most one edge among the three, by the outsider bound,
and its ends would be high. At least two are high in any case.
Indeed two nonadjacent lows with $x,y$ would induce a diamond of
lows. After coloring the exterior its nonadjacent ends have lists
of size at least two, its centers at least three. Repeat a color
on the ends if possible. For disjoint end lists one can choose
the two colors so that some center retains two choices, since
a three-list cannot contain their union.

Name the neighbors $a,b,c$ with $ab$ absent and $c$ high.
If the three span an edge, take either end as $c$. Delete
the twins and identify $a,b$. A coloring would extend to the
twins, so take a critical $J$ through the merged vertex. Expand
its vertices and restore the twins to get $R$. Then
\[
 \rho(R)\le\rho(J)+27-4(5+2\,\mathbf1_{c\in R})\le12.
\]
By the preceding paragraph $R$ contains every high,
in particular $c$, giving $\rho(R)\le4$. Hence $R=V(H)$, $J$ is Ore
and no incidence was lost. Avoid the merged vertex in $J$.
Of the resulting four lows only $c$ could have gained degree,
a contradiction. We have proved that every four has at most one low.

For adjacent lows $x,y$ replace $y$ by a true twin of $x$.
A coloring would give two options at $x$, one allowing $y$ to be
restored (if the other three neighbors of $y$ are rainbow, avoid
their missing color). A critical subgraph $J$ uses the clone,
hence $x$, and all edges of both. The inductive bound applies
even at equal order and size, since we have just excluded twins
in every minimum failure. If $|J|>5$, removing the clone gives
a proper set $R$ with
$10\le\rho(R)\le\rho(J)+7\le12$.
Indeed deleting the degree-four clone raises potential
by seven, and each extra edge would cost four. So $J$ is Ore
and $R$ has no extra edges. Avoid the clone to find
a four of lows. At most two lie on the border, leaving two lows
in $H$, impossible. Thus $J=K_5$ and $x$ lies on a four.

\subsection{Counting a cut}
Following Wang~\cite[density guide, \S7]{WangLean}, group the vertices on no four
by degree. Let $A$ be the lows among them and $B$ those of degree
five. For the set $L$ of all lows put $D=L\cup B$ and $U=V(H)\setminus D$.

Each low on a four has at least three neighbors in $U$. Each low
in $A$ has all four neighbors in $U\cup B$. Thus $A$ is independent
and Lemma~\ref{inc} (or $e(A,B)=0$ if both are empty) gives
\[
 e(D,U)\ge 3|L|+|A|-e(A,B)\ge 3|L|-2|B|.
\]
A vertex of degree five in $U$ has at least two neighbors in $U$ on its
four. For $d\ge6$ we have $d\le3(2d-9)$. Hence
\[
 e(D,U)\le 3\sum_{u\in U}(2d(u)-9)
         =3\bigl(|L|-|B|-\rho(H)\bigr).
\]
Thus $3\rho(H)+|B|\le0$, contrary to $\rho(H)\ge3$.

\clearpage
\section{Logical structure of the proof}\label{sec:skeleton}
Here is a proof skeleton for Theorem~\ref{main}. Write $B(k)$ for
the assertion that every finite simple graph of maximum degree at
most $k$ without a $k$-clique is $(k-1)$-colorable. Decimal numbers
refer to steps within a subproof. Letters refer to the key at the
end of this appendix. A position includes the choice of side.

\subsection*{I. The case of nine}
\begin{steps}
\item Suppose $\neg B(9)$. \why{Assumption for reductio}
\item Choose a counterexample $G$ of least order. Every smaller
graph satisfying the two bounds admits eight colors. \why{From 1}
\item There is a nonempty family of selected partitions of $G$
into two five-free sides. \why{A--C, from 2}
\begin{steps}
\item Minimize internal edges plus counted tree components plus
five per vacancy. Fill the vacancies. \why{B}
\item Call a vertex a release if deletion saves five on its side.
Use the carrier records to index the vertices. Maximize the number
of balanced holds subject to at most one surplus and one deficit
among indices on remaining conflicts. No conflict remains.
\why{B--C}
\end{steps}
\item Fix an arbitrary selected position and name its sides $X,Y$.
\why{Universal introduction}
\item A \emph{witness} on $X$ is a $5$-critical subgraph of $G[X]$. Every degree is four or five. Every high
(degree five) releases, with a four-clique as opposite support.
\why{B, from 3--4}
\item It suffices to reach a position with no witness on $X$,
using selected trials on $X$. \why{Reduction}
\begin{steps}
\item Suppose this is possible from every position on either side.
\why{Temporary assumption}
\item Reach a $4$-colorable $X$. From there reach a $4$-colorable
$Y$. \why{5 and 6.1 twice}
\item Each step on $Y$ preserves $4$-colorability of $X$. \why{B, opposite homomorphism}
\item Use disjoint palettes, contradicting 2. \why{6.2--6.3}
\end{steps}
\item A trial exchanges a clear or large release with an allowed
member of its support. An ordinary move is a trial at a high
with a release mate, excluding detachable endpoints except at
order nine. Sinks refer to ordinary moves. \why{D}
\item Minimize the number $m$ of distinct Ore witness vertex sets
over positions reachable by trials at highs, including zero steps.
\why{Finiteness, from 4 and 7}
\end{steps}

\parthead{I. The case of nine. Ore witnesses}
\begin{steps}[start=9]
\item In any ordinary sink every Ore witness is a quiet nine.
\why{E, from 2--5 and 7}
\begin{steps}
\item Otherwise choose a terminal triangle with a tip adjacent
to a release mate, who is high if the order exceeds nine. \why{E, peeling}
\item If that tip can move, the returning witness loses the
triangle and the other tip. Above nine its cut has size at most
$1+2$. At nine there is no overlap. \why{D--E}
\item Thus the tip is blocked and has a twin opposite.
Undoing the split gives either a second blocked tip or a neighbor
allowing two color repetitions. Both are impossible. \why{E}
\end{steps}
\item At every minimum in 8 all Ore witnesses are quiet nines.
\why{F, from 8--9}
\begin{steps}
\item Go to an ordinary sink. At least $m$ Ore sets occur there.
\why{7--8}
\item Each quiet nine pulls back unchanged, since a new entrant
has a release mate and old releases persist. \why{D, 9}
\item These $m$ or more sets exhaust the original $m$.
Every witness meeting any of them equals that nine. \why{F}
\end{steps}
\item Suppose $m>0$. \why{Assumption for reductio}
\begin{steps}
\item Choose any minimum and either tip of any quiet nine there.
\why{10--11}
\item A trial exists and replaces exactly this nine by a disjoint
quiet nine through the entrant, again at a minimum. \why{F}
\item The carrier is a fully permitted five. There are at least
two different trials at each tip. \why{C and F, from 11.2}
\item Follow all such trials. If $n$ types occur, at least $n+1$
representatives start here, with distinct labels. Each label supplies
at least three representatives. \why{G, from 11.1--11.3}
\item Since $3(n+1)>3n$, one type has at least four representatives.
Four of them, its triangle and its body can be colored last.
\why{G, pigeonhole principle}
\item Thus $G$ admits eight colors, contrary to 2.
\why{2 and 11.5}
\end{steps}
\item $m=0$. \why{Reductio, discharging 11}
\item Reach an ordinary sink with no Ore witness anywhere in it.
\why{9, 10.2 and 12}
\end{steps}

\parthead{I. The case of nine. Non-Ore witnesses}
\begin{steps}[start=14]
\item At any position in the sink, choose one domain per available carrier.
Moves on this board preserve the set of available carriers.
Add loops while possible, then grow paths backwards one at a time.
Fix a position realizing the diagram. \why{H, from 13}
\item Suppose some witness $J$ on $W$ occurs at that position.
\why{Assumption for reductio}
\begin{steps}
\item $J$ is non-Ore. Suppress its original detachable fours to
get a critical non-Ore $J_0$. The surviving highs keep their
edges. \why{13 and I}
\item Reserve the exceptional pairs. For each remaining high
with a high neighbor in $J_0$, choose two qualifying neighbors.
Choices at distinct highs are disjoint and anticomplete.
\why{H, from 14--15.1}
\item Let $H,b,n,\ell$ count choosing highs, reserved pairs,
isolated highs and lows in $J_0$. Then $H\ge3$ and
$\ell\le H+2b+n+2$. \why{I and J}
\item Count choices and designated triangles. Let $q$ count
uncovered lows. Then $H+2q+t\le5$, where $t$ records whether a
high in a triple has both choices off triangles. \why{J--K}
\item If $q>0$, then $H=3$, $b\le2$ and $t=0$. At most two
highs choose on triangles, forcing $t=1$. Thus $q=0$.
\why{K, from 15.2--15.4}
\item Every low of $J_0$ is fixed. A suppression would have left
a releasing low. Hence $J=J_0$, all lows are fixed and $J$
is induced. \why{B, I and 15.5}
\item Move a choosing high $x$ into a spare place. There is a
returning witness $K$ with
$\varnothing\ne S=V(K)\cap(W-x)\subsetneq V(K)$. \why{D, H, 15.3 and 15.6}
\item Each chosen neighbor of $x$ misses some current member
able to try $x$. Thus both are absent from $K$. \why{D and H}
\item $4\le e_K(S,V(K)\minus S)\le0+(5-2)=3$.
\why{D, from 15.6--15.8}
\end{steps}
\item There is no witness at the chosen position.
\why{Reductio, discharging 15}
\item From any selected position either designated side can reach
a witness-free state. \why{4, 8, 13--16, universal introduction}
\item $B(9)$. \why{6 and 17, discharging 1}
\end{steps}

\parthead{II. Induction on the degree bound}
\begin{steps}[start=19]
\item Let $k\ge10$ be arbitrary and suppose $B(k-1)$.
\why{Induction hypothesis}
\item Take any finite simple $G$ with $\Delta(G)\le k$ and no
$k$-clique. \why{Conditional proof}
\item Some maximal independent set $I$ meets every $(k-1)$-clique.
\why{L, extend maximally}
\item The graph $G-I$ has maximum degree at most $k-1$ and
no $(k-1)$-clique. \why{20--21}
\item Color $G-I$ with $k-2$ colors and give $I$ one new color.
\why{19, 21--22}
\item $B(k-1)\Rightarrow B(k)$ for every $k\ge10$.
\why{Discharge 19--20, universal introduction}
\item $\forall k\ge9\,B(k)$. \why{Induction, 18 and 24}\finish
\end{steps}

\subsection*{Lemmas used in the derivation}
\begin{enumerate}[label=\Alph*.,font=\bfseries,itemsep=3pt]
\item Local coloring tests. \hfill Appendix~\ref{sec:local}
\item Saturation and filling. \hfill Lemmas~\ref{saturated} and~\ref{filling}
\item Partners and separation of supports. \hfill Lemmas~\ref{private}--\ref{supply} and~\ref{room}--\ref{sep}
\item Trials, persistence and first return. \hfill Lemmas~\ref{trial}--\ref{return}
\item Ore witnesses in a sink. \hfill Lemma~\ref{block} and Proposition~\ref{orequiet}
\item Exposure and replacement. \hfill Lemmas~\ref{expose}--\ref{replacement}
\item Representatives and the eleven vertices. \hfill Proposition~\ref{noore}
\item Simultaneous choices of neighbors. \hfill Section~\ref{sec:board} and Lemma~\ref{paths}
\item Suppression and a high with two high neighbors. \hfill Section~\ref{sec:suppress} and Lemma~\ref{fork}
\item Density by counting a cut. \hfill Appendix~\ref{sec:density} and Lemma~\ref{inc}
\item Coverage of lows and the cut. \hfill Lemma~\ref{covered} and Proposition~\ref{onepart}
\item An independent set meeting every $(k-1)$-clique. \hfill Lemma~\ref{hit}
\end{enumerate}

\section*{Acknowledgments}
We owe a particular debt to Landon Rabern's work on vertex
partitions, list coloring and the structure of minimum
counterexamples~\cite{Thesis,Notes,CR,CRbig}. We thank Wang for his
preprint~\cite{Wang} and Lean formalization~\cite{WangLean}.
His reverse trials and color repetitions suggested how to simplify
our treatment of the terminal triangles. His grouping of the vertices
outside all fours suggested the cut at the end of Appendix~\ref{sec:density}.

\subsection*{Formalization} This is the second Lean proof in
the bkdb project~\cite{bkdb}. The theorem is \texttt{ThreeEdges.book}. The
main steps are in \texttt{Crossed}, \texttt{HoldSets}, \texttt{DomainWalk},
\texttt{NineOnly}, \texttt{NineEndgame}, \texttt{Exchanges} and \texttt{BookEndgame}.
In the first test of Appendix~\ref{sec:local} we follow
\texttt{PairLists} and \texttt{OneMissing}.
Here we use the vacancy count of Section~\ref{sec:vacancy} also for
the initial filling, keeping the other vacancies fixed. The Lean
development obtains this first filling separately in
\texttt{Partition.FilledState}. A section-by-section guide to the
formalization appears in the annotated version of~\cite{bkdb}.

Separately, we checked the three parts of Wang's Lemma~3.4 in
\href{https://github.com/brianrabern/bkdb/blob/b82ceb56d8e4c406bb08f08a6e5a78b2dc6810a4/proofs/bk9-core/Wang/Lemma34.lean}{Lean}
with his count of tree components. We took the formula of his
Lemma~3.1 as the definition of the potential on a side. We did
not formalize that identity or check either full proof with
the other potential.

\end{document}